\documentclass[11pt,a4paper,reqno]{amsart}
\usepackage[margin=25.5mm]{geometry}
\usepackage{lmodern,amssymb,booktabs,microtype}
\usepackage[hidelinks]{hyperref}
\hypersetup{pdftitle={More than one third of primes are non-Wieferich},
 pdfauthor={Vitaliy Ogarko}}
\numberwithin{equation}{section}
\newtheorem{theorem}{Theorem}[section]
\newtheorem{lemma}[theorem]{Lemma}
\newtheorem{proposition}[theorem]{Proposition}
\theoremstyle{remark}
\newtheorem{remark}[theorem]{Remark}
\newcommand{\Q}{\mathbb Q}
\newcommand{\Z}{\mathbb Z}
\newcommand{\W}{\mathcal W}
\newcommand{\N}{\mathcal N}
\newcommand{\FW}{F_{\rm W}}
\newcommand{\FN}{F_{\rm N}}
\newcommand{\dd}{\,\mathrm d}
\newcommand{\pos}[1]{\bigl(#1\bigr)_{+}}
\DeclareMathOperator{\diag}{diag}
\DeclareMathOperator{\rk}{rank}
\DeclareMathOperator{\lcm}{lcm}
\newcommand{\tr}{^{\mathsf T}}
\allowdisplaybreaks[1]
\title[Non-Wieferich primes]{More than one third of primes\\ are non-Wieferich}
\author{Vitaliy Ogarko}
\address{School of Earth and Oceans,
The University of Western Australia, Perth, Australia}
\email{vitaliy.ogarko@uwa.edu.au}
\thanks{ORCID \href{https://orcid.org/0000-0003-2487-109X}{0000-0003-2487-109X}}
\date{24 December 2026 \quad (v9.8)}

\newcommand{\F}{\mathbb F}
\newcommand{\op}{O_p}
\begin{document}
\begin{abstract}
We prove that the odd primes $p$ satisfying $2^{p-1}\not\equiv1\pmod{p^2}$
have lower natural density greater than $0.336767575$ among the primes.
Their lower density with weight $(\log p)/p$ exceeds $0.4745826489$.
We use principal submatrices of Bachmann's rational matrix with
different cutoffs for even and odd indices. Reflection and interpolation
of the regular parts of the boundary sums give repeated divisibility
on a subspace of the reflected vectors. For thirteen even indices per
eleven odd indices we determine the optimal bounds implied by the
resulting inequality. To improve the natural density bound we extract
additional factors from unpaired even indices and combine nine choices
of the cutoffs at different scales.
\end{abstract}
\maketitle

\section{Introduction}
For an odd prime $p$, write $q_p(2)=(2^{p-1}-1)/p$. We say that $p$ is
\emph{Wieferich} to base $2$ if $p\mid q_p(2)$. Let $\W$ denote the set
of such primes and $\N$ its complement among the odd primes.
This congruence occurs in Wieferich's criterion for the first case of
Fermat's last theorem \cite{Wieferich}.
If $q_p(2)$ behaved like a uniformly chosen residue modulo $p$, one
would expect $\N$ to have natural density one among the primes. We prove the following
unconditional bounds. Write $\pi(x)$ for the number of primes up to $x$.

\begin{theorem}\label{thm:natural}
The lower natural density of $\N$ among the primes satisfies
\[
 \liminf_{x\to\infty}\frac{\#\{p\le x:p\in\N\}}{\pi(x)}>0.336767575 .
\]
\end{theorem}

\begin{theorem}\label{thm:log}
For the logarithmic weight $(\log p)/p$ we have
\[
 \liminf_{x\to\infty}\frac{1}{\log x}
 \sum_{\substack{p\le x\\p\in\N}}\frac{\log p}{p}
 \ >\ 0.4745826489 .
\]
\end{theorem}

\begin{remark}
By partial summation, Theorem~\ref{thm:log} also implies that the lower
logarithmic density of $\N$ among the primes satisfies
\[
 \liminf_{x\to\infty}\frac{1}{\log\log x}
 \sum_{\substack{p\le x\\p\in\N}}\frac{1}{p}>0.4745826489 .
\]
\end{remark}

The normalization in Theorem~\ref{thm:log} follows from
$\sum_{p\le x}(\log p)/p=\log x+O(1)$. These estimates leave open
whether $\W$ is infinite and whether it has natural density zero among the primes.

Put $R=1957/576-(169/144)\log 2-0.182568-109/2520$ and $I=1728/385$.
For the ratio $13:11$ of even to odd indices, the single inequality
in Proposition~\ref{prop:budget} gives a lower natural density of
at least $0.3359395064$ and the weighted bound $1-R/I$.
Theorems~\ref{thm:optimal} and~\ref{thm:optlog} determine the exact
limits of that inequality. Theorem~\ref{thm:natural} uses additional
inequalities with different cutoffs. One of these also gives
Theorem~\ref{thm:log} by logarithmic averaging.

\subsection{Related work}
Under the $abc$ conjecture, Silverman \cite{Silverman} obtained a lower
bound of order $\log x$ for the counting function of non-Wieferich primes.
Assuming Erd\H{o}s's conjecture that every odd positive integer is the
sum of a squarefree number and a power of two, Granville and Soundararajan
\cite[Theorem~1]{GranvilleSoundararajan} proved that $\N$ has positive
upper natural density among the primes.
Bachmann \cite{Bachmann} proved unconditionally that there are infinitely
many such primes by adapting a determinant method of Matsusaka \cite{Matsusaka} for finite multiple
zeta values. Nishibuchi~\cite{Nishibuchi} used a related argument for
non-Wall--Sun--Sun primes, retaining a principal block and accounting
for each of the remaining rows and columns.

The preprint \cite{Diderot} reports a lower natural density of at least
$0.1600626595\ldots$ for $\N$. Its Theorem~2 gives the exact rank of
the full locally scaled block below $p/2$ for $p\ge7$. Section~\ref{sec:rank}
uses intermediate identities from \cite{Diderot} to bound the ranks,
including those of shorter blocks, without invoking the exact-rank theorem.

\subsection{Why the determinant controls the count}
A nonzero integer of limited size can have only so many prime factors,
counted with multiplicity. Here the integer is a determinant. At a
Wieferich prime its valuation has an additional lower bound that depends
on the ratio of the prime to the dimension. A prime receiving little
weight at one dimension can receive more at another. Every factor
forced independently of the Wieferich condition leaves less room for
this extra divisibility.

\subsection{Outline}
First we bound the contribution to $\log|\det A_n|$ that can come
from the extra divisibility at Wieferich primes. Bachmann's matrix $A_n$ satisfies
$\log|\det A_n|\le (13/4+o(1))n^2$ when $\det A_n\ne0$.
The sign argument in Section~\ref{sec:matrix} proves nonsingularity
at every scale, including for the principal submatrices used below.
Sections~\ref{sec:rank}--\ref{sec:reflection} give the rank bound
at Wieferich primes and identify contributions common to all primes
in the relevant ranges.

Next we increase the proportion of even indices to gain more factors
of two. For an odd prime $p$, indices with a common square modulo $p$
form a block. On selected blocks we divide a common vector by $p$ on
both sides of the matrix. Stronger congruences for suitable combinations
permit a second division on the enlarged lattice, even when some offsets
are missing (Section~\ref{sec:unequal}).

Finally, Section~\ref{sec:count} combines dimensions in geometric
progression with ratio $1/6$. Even without the second division this
gives a lower natural density exceeding $0.3344>1/3$
(Remark~\ref{rem:threshold}). For the sharper bound in
Theorem~\ref{thm:natural}, Section~\ref{sec:joint} uses both divisions
and combines 32 dilates of nine profiles. One profile suffices for
Theorem~\ref{thm:log}.

The table gives leading coefficients after division by $n^2$,
with upper bounds in the first row and lower bounds in the others.
\begin{center}
\begin{tabular}{@{}lll@{}}
\toprule
Quantity & Consecutive indices & Ratio $13:11$\\
\midrule
Logarithm of absolute determinant & $13/4$ & $1957/576$\\
Contribution at $2$ & $\log 2$ & $(169/144)\log 2$\\
Reflected blocks & $13/8-\log 2-(3/4)\log 3$ & $0.182568$\\
Parity near $p=2n$ & $2/35$ & $109/2520$\\
\bottomrule
\end{tabular}
\end{center}
The gain from the reflected blocks and the even indices exceeds the
increase in the determinant bound and the loss near $2n$. The extra
weight for Wieferich primes is unchanged. Proposition~\ref{prop:four}
counts factors in the determinant without assigning them to individual
Smith invariants.

\subsection*{Formal verification}
The mathematical results of this paper and its supplement have been
formalised in Lean~4. The development incorporates the
\href{https://github.com/davidamartinez/non-wieferich-density}{Lean supplement} to~\cite{Diderot},
including its adaptations of
\href{https://github.com/henrik3141/NonWolstenholmeWieferichLean}{Henrik Bachmann's code}.
The Zenodo archive (\href{https://doi.org/10.5281/zenodo.25606957}{doi:10.5281/zenodo.25606957}) includes Lean checkpoint~33, a guide, numerical
certificates and replay instructions. Start with \texttt{Checkpoint33.lean}
for the formal statements. The archive includes both the proof of Lemma~\ref{lem:cancel}
given here and an alternative finite-field proof. The proofs in this paper can be read independently of Lean.

\section{The matrices and their determinants}\label{sec:matrix}
\subsection{Boundary sums}
For $j=1,2$ and each integer $u\ge1$, define
\begin{equation}\label{eq:g}
 g_j(u)=\sum_{\substack{0<e<2u\\ e\ {\rm odd}}}
          \left(\frac2e\right)^j
       -\sum_{\substack{0<e<3u\\3\nmid e\\e\not\equiv u\pmod 2}}
          \left(\frac3e\right)^j.
\end{equation}
These differences of boundary sums arise in \cite[(2.2)]{Bachmann}
for the interval $(1/3,1/2)$ and parity modulus $2$. Indeed, at an
endpoint $1/d$, the positive integers $|di-1|<du$ with
$i\equiv u\pmod2$ run through the two residue classes
$\pm(du-1)\bmod 2d$. For $d=2,3$ we thus obtain the two sets of
denominators in \eqref{eq:g}.

For each integer $n\ge1$, define the $n\times n$ matrix $K_n$ by
\begin{equation}\label{eq:K}
 (K_n)_{ab}=
 \begin{cases}
 \displaystyle\frac{2a(g_1(a)-g_1(b))}{b^2-a^2},& a\ne b,\\[4pt]
 g_2(a),&a=b .
 \end{cases}
\end{equation}
Put $M_a=n+a$ for odd $a$ and $M_a=\max(n+a,3a)$ for even $a$.
With $s_a=2\lcm(1,\ldots,M_a)$, set $D_n=\diag(s_1,\ldots,s_n)$ and
$A_n=D_nK_nD_n$. We also allow odd dimensions, whereas
\cite{Bachmann} treats even dimensions. Write $v_p$ for the valuation
on $\Q$ with $v_p(p)=1$ and $v_p(0)=+\infty$.

\begin{lemma}[Denominator estimate, cf.\ {\cite[Lemma~4]{Bachmann}}]\label{lem:size}
The entries of $A_n$ are integers. If $\det A_n\ne0$, then
\[
 \log|\det A_n|\le (13/4+o(1))n^2.
\]
\end{lemma}
\begin{proof}
Each denominator $e$ in \eqref{eq:g} with $u=a$ divides $s_a$.
For the second sum and odd $a$, this follows from $2\mid e$ and
$e/2<3a/2\le n+a$. Thus the diagonal entries are integers.
For the off-diagonal entries we use
\[
 \frac{2a}{b^2-a^2}=\frac1{b-a}-\frac1{b+a}.
\]
Both $|b-a|$ and $b+a$ divide each of $s_a,s_b$. For the term involving
$g_1(a)$, the factor $s_a$ clears the denominators of the boundary sum
and $s_b$ clears those of the displayed coefficient. For the term
involving $g_1(b)$, their roles are reversed.

Since the entries of $K_n$ are $O(\log(2n))$, expanding the determinant
gives $\log|\det K_n|\le O(n\log(2n))$ if it is
nonzero. By the prime number theorem,
$\log\lcm(1,\ldots,M)=M+o(M)$, uniformly for $n\le M\le3n$.
Summing separately over odd and even indices, we obtain
\[
 \frac{2}{n^2}\sum_{a=1}^n\log s_a
 =\int_0^1\big(1+x+\max(1+x,3x)\big)\dd x+o(1)=\frac{13}4+o(1).
\]
\end{proof}

\subsection{Nonvanishing in every dimension}
Write $K_n=\diag(2a)_{a=1}^n S_n$. The symmetric matrix $S_n$ has entries
\[
 S_{ab}=\frac{g_1(a)-g_1(b)}{b^2-a^2}\quad(a\ne b),
 \qquad S_{aa}=\frac{g_2(a)}{2a}.
\]
Taking differences with step two preserves the parity condition in
\eqref{eq:g} and avoids estimating the harmonic sums separately.

\begin{lemma}\label{lem:sign}
For every $n\ge1$, the odd principal block of $S_n$ is positive
definite and the even principal block is negative definite. In particular
$\operatorname{sgn}\det K_n=(-1)^{\lfloor n/2\rfloor}$.
\end{lemma}
\begin{proof}
For either parity and $j=1,2$, cancellation in \eqref{eq:g} gives
\begin{equation}\label{eq:step}
 g_j(u+2)-g_j(u)=
 \sum_{r\in\{1,3\}}\left(\frac2{2u+r}\right)^j
 -\sum_{r\in\{1,5\}}\left(\frac3{3u+r}\right)^j .
\end{equation}
For $z=u+1$ let
\[
 D(u)=\frac{14z}{(4z^2-1)(9z^2-4)}.
\]
The right-hand side of \eqref{eq:step} for $j=1$ simplifies to $-D(u)$.
Differentiating this rational function with respect to $u$ and changing
the sign gives the right-hand side for $j=2$, namely $D'(u)$. Since $z/(4z^2-1)$ and $1/(9z^2-4)$
are positive and strictly decreasing for $z\ge2$, both differences
are negative. Also,
\[
 0<D(u)\le\frac7{72}\left(\frac1{u^2}-\frac1{(u+2)^2}\right),
\]
as $(4z^2-1)(9z^2-4)-36(z^2-1)^2=47z^2-32>0$.
Telescoping gives $|S_{ab}|\le 7/(72a^2b^2)$ for distinct
$a,b$ of the same parity.

Along the odd indices, $g_2$ decreases to
$[4(1-2^{-2})-9\cdot2^{-2}(1-3^{-2})]\zeta(2)=\zeta(2)$ by
\eqref{eq:g}. Along the even indices it decreases from $g_2(2)=-1106/225$.
Thus for every $a$,
\[
 \sum_{\substack{b\ne a\\b\equiv a\pmod2}}|S_{ab}|
 \le \frac{7\pi^2}{432a^2}<\frac1{2a}<|S_{aa}|.
\]
The two definiteness assertions follow from strict diagonal dominance
and the signs of the diagonal entries. Ordering the odd indices first,
write
$S_n=\left(\begin{smallmatrix}P&U\\U\tr&Q\end{smallmatrix}\right)$.
The Schur complement $Q-U\tr P^{-1}U$ is negative definite.
The identity
$\det S_n=\det P\det(Q-U\tr P^{-1}U)$ gives the stated sign,
since the row factors $2a$ are positive.
\end{proof}

\section{Rank bounds at and below the first poles}\label{sec:rank}
For a prime $p\ge5$, put
\[
 T_p=\{t\in2\Z:p/3<t<p/2\},\qquad
 s(p)=|T_p|=\lfloor p/4\rfloor-\lfloor p/6\rfloor=p/12+O(1).
\]
For $i=0,1$, let $B_i$ be the sum of $1/j$ over $p/3<j<p/2$ with
$j\equiv i\pmod 2$. We use the congruence
\begin{equation}\label{eq:fermat}
 B_0-B_1\equiv q_p(2)\pmod p .
\end{equation}
Dobson \cite[p.~5]{Dobson} records this congruence as a consequence of
Sun's work \cite[Corollary~1.3]{Sun}. Bachmann uses it for $p>5$ in the
proof of \cite[Lemma~1(ii)]{Bachmann}. We give a direct proof for $p\ge5$.
Put
$H(x)=\sum_{1\le j\le xp}1/j$ for $0<x<1$. Expanding $2^p-2$
by the binomial theorem and dividing by $p$, we obtain
$2q_p(2)\equiv\sum_{j=1}^{p-1}(-1)^{j-1}/j\equiv-H(1/2)$.
Reflecting the odd terms by $j\mapsto p-j$ and summing the even
terms separately gives, for $x=1/2,1/3$,
\[
 2H(x)\equiv H(x/2)+H((1-x)/2)-H(1/2)\pmod p .
\]
Thus $H(1/4)\equiv3H(1/2)/2$ and $H(1/6)\equiv H(1/3)+H(1/2)$
modulo $p$. Substitution gives
\[
 B_0-B_1=H(1/4)-H(1/6)-H(1/2)+H(1/3)\equiv q_p(2)\pmod p .
\]
Define
\[
 E_a(t)=\frac1{t+a}-\frac1{t-a},\qquad
 O_b(t)=\frac1{t+b}+\frac1{t-b}.
\]
The poles at indices in $T_p$ obstruct the original rank argument
below $p=3n$.

\subsection{The ordinary indices}
Put $h=\min(n,(p-1)/2)$. Let $R_p=T_p\cap[1,h]$ be the set of pole
indices and $N_p=\{1,\ldots,h\}\setminus R_p$ the set of ordinary
indices. Set
$c_{ab}=2a/(b^2-a^2)$ if $a\ne b$ and $c_{aa}=0$.

\begin{lemma}\label{lem:shift}
For $a,b\in N_p$ one has
\begin{equation}\label{eq:shift}
 \sum_{t\in T_p}E_a(t)O_b(t)
 \equiv (K_n)_{ab}+2c_{ab}(B_{a\bmod2}-B_{b\bmod2})\pmod p .
\end{equation}
\end{lemma}
\begin{proof}
For $u\in N_p$ and $j=1,2$, consider
\[
 \sum_{t\in T_p}\left(\frac1{(t+u)^j}
                  +\frac{(-1)^{j+1}}{(t-u)^j}\right).
\]
We shift both intervals back to $(p/3,p/2)$, summing throughout over
integers of parity $u$. The unshifted sums contribute $2B_{u\bmod2}$
for $j=1$ and cancel for $j=2$.

At the endpoint $p/d$, the upper and lower windows are
$(p/d,p/d+u)$ and $(p/d-u,p/d)$. An integer $l$ in one of these
windows has $e=|dl-p|$ with $0<e<du$. The upper window gives
$e\equiv du-p\pmod{2d}$ and the lower one gives its negative.
All window integers lie strictly between $-p$ and $p$. Only the lower
window for $d=3$ can contain zero. For zero to occur as a summation
index, we must have $u$ even and $u>p/3$, contrary to $u\in N_p$. Thus $l^{-j}$ reduces to
$(d/e)^j$ above the endpoint and $(-d/e)^j$ below it.
At the right endpoint we subtract the lower window from the negatively
shifted sum, giving the sign $-(-1)^{j+1}(-1)^j=1$. Both signs reverse
at the left endpoint. The identities hold even for overlapping windows.

Since $p$ is prime to $6$, the two classes for each $d$ give precisely
the denominators in \eqref{eq:g}. Thus the windows contribute $g_j(u)$
modulo $p$. For $a\ne b$, apply the case $j=1$ to $E_a O_b=c_{ab}(O_a-O_b)$.
For $a=b$, the product is $(t+a)^{-2}-(t-a)^{-2}$, so the case $j=2$ applies.
\end{proof}

\subsection{Restoring the pole indices}
Let $e_p,o_p$ denote the numbers of even and odd indices in $N_p$,
respectively. For an integral matrix, write $\rk_p$ for its rank
over $\mathbb F_p$.

\begin{proposition}\label{prop:rank}
For $p\ge5$ and $n\ge1$,
\begin{equation}\label{eq:rank}
 \rk_p A_n\le s(p)+2(n-h)+
 \begin{cases}
 0,&p\in\W,\\
 2\min(e_p,o_p),&p\in\N .
 \end{cases}
\end{equation}
\end{proposition}
\begin{proof}
In the leading block of $K_n$ of order $h$, the only possible denominator
in \eqref{eq:g} divisible by $p$ is $e=p$ in the second sum for
$a\in R_p$. The pole terms of $g_1(a),g_2(a)$ are $-3/p,-9/p^2$,
respectively. For distinct indices, $b^2-a^2$ is a unit modulo $p$.

Multiply the rows and columns indexed by $R_p$ by $p$. The resulting
block is $p$-integral. Further integral row and column scalings give
the leading block of $A_n$, since $p\mid s_a$ for $a\in R_p$.
These scalings cannot increase the rank. With $R_p$ first,
the locally scaled block reduces to
\[
 \begin{pmatrix}
  -9I & 3V\tr\\
  -3U & K_{N_pN_p}
 \end{pmatrix},\qquad
 U_{at}=E_a(t),\quad V_{at}=O_a(t)\quad(a\in N_p,\ t\in R_p).
\]
Here $K_{N_pN_p}$ is the principal submatrix of $K_n$ on the ordinary indices.
The off-diagonal blocks follow from $-3c_{tb}=3O_b(t)$ and
$3c_{at}=-3E_a(t)$. The Schur complement of $-9I$ is
\[
 K_{N_pN_p}-UV\tr
 \equiv\sum_{t\in T_p\setminus R_p} E_{N_p}(t)O_{N_p}(t)\tr+C\pmod p ,
\]
where $E_{N_p}(t)$ and $O_{N_p}(t)$ are columns indexed by $N_p$ and
$C_{ab}=-2c_{ab}(B_{a\bmod2}-B_{b\bmod2})$ by Lemma~\ref{lem:shift}.
This formula also holds when $R_p$ is empty.
The sum has rank at most $s(p)-|R_p|$. For Wieferich primes,
$C$ vanishes by \eqref{eq:fermat}. Its two same-parity
blocks always vanish, so its rank is at most $2\min(e_p,o_p)$.
The pole block has rank $|R_p|$. Each of the $n-h$ omitted indices
adds at most two to the rank, proving \eqref{eq:rank}.
\end{proof}

\subsection{Two piecewise linear functions}
Write $x_+=\max(x,0)$. For $t\ge0$ define
\begin{equation}\label{eq:profiles}
 \FW(t)=\pos{\min(11t/12-1,\,1-t/12)},\qquad
 \FN(t)=\pos{\FW(t)-t/3}.
\end{equation}
By the Smith normal form, the valuation of the determinant of a
nonsingular integer matrix of order $n$ is at least $n$ minus its
rank modulo $p$. For $p\in\W$, Proposition~\ref{prop:rank} therefore gives
\[
 v_p(\det A_n)\ge 2h-n-s(p).
\]
For $p\ge5$ of either type, the loss in this lower bound is at most
$2e_p\le p/3$, since each remaining even index is at most $p/3$.
Taking positive parts yields the uniform bounds
\begin{equation}\label{eq:both}
 v_p(\det A_n)\ge
 \begin{cases}
 n\FW(p/n)-O(1),&p\in\W,\\
 n\FN(p/n)-O(1),&p\in\N .
 \end{cases}
\end{equation}
Here $\FW$ is supported on $[12/11,12]$ with maximum $5/6$ at $2$,
and $\FN$ on $[12/7,12/5]$ with maximum $1/6$ at $2$.
Both graphs are triangular on their supports, so
\begin{equation}\label{eq:areas}
 I_{\rm W}=\int_0^\infty\FW(t)\dd t=\frac{50}{11},\qquad
 I_{\rm N}=\int_0^\infty\FN(t)\dd t=\frac{2}{35}.
\end{equation}

\section{The factor at two}\label{sec:two}
\begin{proposition}\label{prop:two}
For $n\ge2$ one has
\[
 v_2(\det A_n)\ge v_2(\det K_n)\ge n^2-O(n\log n).
\]
\end{proposition}

\subsection{An even power series}
For each integer $r\ge0$, put $f_j(2r)=\sum_{i=1}^r(2i-1)^{-j}$ and
$f=f_1$. Removing the odd multiples of $3$ in \eqref{eq:g} gives
\begin{equation}\label{eq:even}
 g_j(2s)=2^j f_j(4s)-3^j f_j(6s)+f_j(2s),\qquad j=1,2 .
\end{equation}

\begin{lemma}\label{lem:series}
There is a power series $\Gamma(y)=\sum_{e\ge1}\gamma_e y^e$
over $\Q_2$, convergent on $\Z_2$, such that for integers $s\ge1$
\begin{equation}\label{eq:gamma}
 g_1(2s)=\Gamma(s^2),\qquad
 \frac{g_2(2s)}{4s}=-\frac14\Gamma'(s^2),\qquad
 v_2(\gamma_e)=2e-v_2(2e)\quad(e\ge1).
\end{equation}
\end{lemma}
\begin{proof}
Let $P_k(r)=\sum_{i=1}^r i^k$ denote the power sum polynomial. The
geometric series for $(2i-1)^{-1}$ gives
\[
 f(2r)=-\sum_{k\ge0}2^kP_k(r)=\sum_{d\ge1} C_d r^d .
\]
With the convention $B_1^+=1/2$ for the Bernoulli numbers,
Faulhaber's formula gives
\begin{equation}\label{eq:faul}
 C_d=-\sum_{k\ge d-1}\frac{2^k}{d}
           \binom{k}{d-1}B^+_{k+1-d}.
\end{equation}
Indeed, $v_2(B_j^+)\ge-1$ by the von Staudt--Clausen theorem and the
values for $j=0,1$ and odd $j>1$. Thus every coefficient of
$2^kP_k$ has valuation at least $k-1-\log_2(k+1)$. This uniform bound
gives convergence on $\Z_2$ and justifies collecting like powers.
In particular, $v_2(C_d)\ge d-2-\log_2 d$.

The recurrence $f(N+2)-f(N)=1/(N+1)$ extends by continuity from
the nonnegative even integers to all $N\in2\Z_2$.
Summing from $-2r$ to zero in steps of two gives $f(-2r)=f(2r)$
for every positive integer $r$. This is an identity of power series,
since the positive integers accumulate at zero in $\Z_2$ (take
$r=2^k$). Hence only even powers occur.
Equation~\eqref{eq:even} now gives
\[
 \gamma_e=C_{2e}(2^{2e+1}-3^{2e+1}+1).
\]
For even $d\ge2$, the first two terms in \eqref{eq:faul} have valuations
$d-1-v_2(d)$ and $d-1$, respectively. All remaining terms have
valuation at least $d-v_2(d)$. Thus the first term alone has minimal
valuation, and $v_2(C_d)=d-1-v_2(d)$.
Since $2^{d+1}-3^{d+1}+1\equiv2\pmod4$, the asserted valuation follows.

Finally, evenness gives $f'(0)=0$. Differentiating the recurrence
and summing, we obtain $f'(2r)=-f_2(2r)$. Hence the extension
$G(u)=2f(2u)-3f(3u)+f(u)=\Gamma(u^2/4)$ on $2\Z_2$ satisfies
$-G'(2s)=g_2(2s)$ by \eqref{eq:even}. The chain rule proves the
diagonal identity.
\end{proof}

\subsection{An explicit bound by divided differences}\label{sec:second}
\begin{proof}[Proof of Proposition~\ref{prop:two}]
It suffices to bound $v_2(\det S_n)$ from below, since both diagonal
scalings are integral. Put $m=\lfloor n/2\rfloor$ and order the even
indices first. For $a=2s$, write $y_a=s^2$. For even $a,b$,
Lemma~\ref{lem:series} gives
\[
 S_{ab}=-\frac14\sum_{i,j\ge0}\gamma_{i+j+1}y_a^iy_b^j .
\]
For $a\ne b$ this is a divided difference, and for $a=b$ it follows
by differentiation. For even $a$ and odd $b$, we use the expansion
\[
 S_{ab}=\frac{\Gamma(y_a)-g_1(b)}{b^2-4y_a}
       =\sum_{i\ge0}c_{ib}y_a^i,\qquad
 c_{ib}=-\frac{4^ig_1(b)}{b^{2i+2}}+
       \sum_{e=1}^i\frac{4^{i-e}\gamma_e}{b^{2(i-e)+2}}.
\]
The expansion converges because $b$ is a unit in $\Z_2$.

Put $\ell=\lfloor\log_2(3n)\rfloor$ and $x_r=y_{2r}=r^2$ for $1\le r\le m$. Write
\[
 V_m=\sum_{1\le s<r\le m}v_2(x_r-x_s).
\]
We shall prove the finite inequality
\begin{equation}\label{eq:finite-v2}
 v_2(\det S_n)\ \ge\ 2V_m+2m(m-1)-(3n-2m)\ell .
\end{equation}

Order the even indices first. For $0\le i<m$ and any function $f$
defined on the nodes, define the divided difference of order $i$ on
the first $i+1$ nodes by
\[
 \mathcal D_i f=
 \sum_{r=1}^{i+1}
 \frac{f(x_r)}{\prod_{\substack{1\le s\le i+1\\s\ne r}}(x_r-x_s)} .
\]
Apply $\mathcal D_i$ to the original even rows of $S_n$ to obtain
row $i+1$, leaving the odd rows fixed. The resulting linear map $T$
is lower triangular with diagonal entries
$\prod_{s<r}(x_r-x_s)^{-1}$ for $1\le r\le m$ and $1$ elsewhere.
Applying the same transformation to the columns gives $B=TS_nT\tr$,
whence
\begin{equation}\label{eq:det-change}
 v_2(\det S_n)=2V_m+v_2(\det B).
\end{equation}

For an indeterminate $z$, partial fractions give
\[
 \mathcal D_i\!\left(\frac1{1-xz}\right)
   =\frac{z^i}{\prod_{r=1}^{i+1}(1-x_rz)} .
\]
Comparing coefficients, we find that $\mathcal D_i(x^k)$ vanishes
for $k<i$ and is an integer for $k\ge i$. Since each operator is a
fixed finite linear combination of evaluations, we may apply it
termwise to the convergent series above.

In the even block, after taking divided differences of orders $i,j$,
only monomials of total degree $w\ge i+j$ can contribute. Their
coefficients $-\gamma_{w+1}/4$ have valuation $2w-v_2(2w+2)$ by Lemma~\ref{lem:series}. Since
$2w-\log_2(2w+2)$ is increasing for $w\ge0$ and
$2(i+j)+2\le4m-2\le3n$, we may take the ceiling of
the lower bound $2(i+j)-\log_2(3n)$. Thus
\[
 v_2(B_{i+1,j+1})\ge 2(i+j)-\ell .
\]
For a mixed entry of order $i$, each surviving degree $w\ge i$
has coefficient $c_{wb}$ of valuation at least
$\min(2w-\ell,\,2w-\log_2(2w+2))$. Indeed,
$v_2(g_1(b))\ge-\ell$ and the terms involving $\gamma_e$ have
valuation $2w-v_2(2e)$ for $1\le e\le w$. The same monotonicity
argument gives the lower bound $2i-\ell$ for this entry. In the
unchanged odd block the lower bound is $-3\ell$ by
\eqref{eq:g}--\eqref{eq:K}, using $v_2(2a)\le\ell$ and $v_2(b^2-a^2)\le2\ell$ for distinct indices.

In each term of the determinant expansion, the row and column orders
contribute
$4\sum_{i=0}^{m-1}i=2m(m-1)$. We subtract $\ell$ for each of the $n$
entries and a further $2\ell$ for each of at most $n-m$ odd--odd
entries. This proves \eqref{eq:finite-v2} by \eqref{eq:det-change}.
Finally, $V_m=\sum_{r=1}^m v_2((2r-1)!/r)=m^2+O(m\log(2m))$
by Legendre's formula. Since $4m^2=n^2+O(n)$, the bound for $S_n$
and the integral diagonal scalings prove the proposition.
\end{proof}

\section{Reflection at primes below the dimension}\label{sec:reflection}
The rank bounds of Section~\ref{sec:rank} give no positive main term
for $p<n$. We group indices according to their squares modulo $p$.
After reduction, the indices with a common nonzero square form a
block. We use reflection to prove that certain blocks of odd order
are singular.

\begin{proposition}\label{prop:small}
Let $\sqrt{3n}<p<n$ be prime. Write $n=Kp+r$, $0\le r<p$, and put
$b=\min(r,p-1-r)$. Then
\begin{equation}\label{eq:small}
 v_p(\det A_n)\ge
 \left\lceil\frac b2\right\rceil+
 \left\lfloor\frac{\min(b,p/3)}2\right\rfloor .
\end{equation}
Consequently, with $\gamma=13/8-\log2-(3/4)\log3$,
\begin{equation}\label{eq:gammaG}
 \sum_{\sqrt{3n}<p<n}v_p(\det A_n)\log p\ge(\gamma-o(1))n^2 .
\end{equation}
\end{proposition}

\subsection{Reduction to blocks}
Here $p\ge5$ and $p\le M_x\le3n<p^2$ for $1\le x\le n$.
Since $v_p(s_x)=1$, $p^2K_n$ is $p$-integral and has the same
rank as $A_n$ modulo $p$. For $j=1,2$, put
\begin{equation}\label{eq:residue}
 \rho_j(x)=
 \sum_{\substack{\ell>0,\ \ell p<2x\\\ell\ {\rm odd}}}
       \left(\frac2\ell\right)^j
 -
 \sum_{\substack{\ell>0,\ \ell p<3x\\3\nmid\ell\\
                          \ell\not\equiv x\pmod2}}
       \left(\frac3\ell\right)^j .
\end{equation}
Separating the terms in \eqref{eq:g} with $e=\ell p$, we see that
$g_j(x)-p^{-j}\rho_j(x)$ is $p$-integral. Each such $\ell$ is less
than $3n/p<p$.

For distinct $x,y$, the entry $p^2(K_n)_{xy}$ vanishes modulo $p$
unless $y\equiv\pm x\pmod p$, since $g_1$ has at most a simple pole.
The blocks for nonzero squares have index sets
\[
 C_a=\{1\le x\le n:x\equiv\pm a\pmod p\},
 \qquad 1\le a\le(p-1)/2,
\]
and the multiples of $p$ form a separate block, which we omit
in the lower bound. For $x\in C_a$, write
$x=\sigma_x a+k_xp$ with
$\sigma_x\in\{1,-1\}$. Then
\[
 (y^2-x^2)/p\equiv 2a(\sigma_y k_y-\sigma_x k_x)\pmod p
 \qquad(x,y\in C_a).
\]
For $x\ne y$ the signed difference has absolute value $|y-x|/p$
or $(x+y)/p$, strictly between zero and $p$. By \eqref{eq:K}, the
block is the reduction of the rational matrix
\begin{equation}\label{eq:block}
 \Pi_{xy}=
 \begin{cases}
 \displaystyle\frac{\sigma_x(\rho_1(x)-\rho_1(y))}
 {\sigma_y k_y-\sigma_x k_x},&x\ne y,\\[4pt]
 \rho_2(x),&x=y.
 \end{cases}
\end{equation}
All denominators are units at $p$. Reduction cannot increase rank,
so the corank modulo $p$ is at least the sum of the rational coranks
of these blocks.

\subsection{A singularity forced by reflection}
For $1\le a\le b$, the set $C_a$ has exactly $2K+1$ elements.
We index them by $-K,\ldots,K$, writing
\[
 x_0=a,\qquad x_k=kp+a,\qquad x_{-k}=kp-a\qquad(1\le k\le K).
\]
Indeed, $a\le r$ ensures that $Kp+a$ is included, while $a<p-r$
excludes $(K+1)p-a$. The strict inequality accounts for the term
$p-1-r$ in the definition of $b$.

\begin{lemma}\label{lem:reflect}
If $1\le a\le b$ and either $a$ is odd or $a<p/3$, then the matrix
\eqref{eq:block} on $C_a$ is singular over $\Q$.
\end{lemma}
\begin{proof}
We claim that for $j=1,2$,
\begin{equation}\label{eq:reflect}
 \rho_j(x_0)=0,\qquad
 \rho_j(x_k)=\rho_j(x_{-k})\quad(1\le k\le K).
\end{equation}
At $x_0$ the first sum in \eqref{eq:residue} is empty. The only
possible term in the second sum is $\ell=1$, which would require
$a>p/3$ and $a$ even.

For $k\ge1$, the numbers $kp\pm a$ have the same parity.
The first sum can change only at $\ell=2k$, which is even. The second
sum excludes $\ell=3k$. For $a<p/3$ no other threshold is crossed.
For $a>p/3$ the center is odd by hypothesis. The only other candidates,
$3k\pm1$, have the same parity as $kp\pm a$ and are thus excluded.
This proves \eqref{eq:reflect}.

Set $\epsilon_i=1$ for $i\ge0$ and $\epsilon_i=-1$ for $i<0$.
Multiplying row $i$ by $\epsilon_i$ gives a matrix $L$ with
\[
 L_{ij}=\frac{\rho_1(x_i)-\rho_1(x_j)}{j-i}\quad (i\ne j),
 \qquad L_{ii}=\epsilon_i\rho_2(x_i).
\]
By \eqref{eq:reflect}, $L_{-i,-j}=-L_{ij}$ even at the central
entry. Thus reversal conjugates $L$ to $-L$. Since the order is
odd, $\det L=-\det L$, proving the lemma.
\end{proof}

\begin{proof}[Proof of Proposition~\ref{prop:small}]
Each of the $\lceil b/2\rceil$ odd centers and the
$\lfloor\min(b,p/3)/2\rfloor$ even centers in Lemma~\ref{lem:reflect}
contributes at least one to the corank. The Smith normal form now
gives \eqref{eq:small}.

For $0<t\le1$, let $u=\{1/t\}$ be the fractional part of $1/t$, and put
\[
 d(t)=\min(u,1-u),\qquad
 c(t)=\frac t2\bigl(d(t)+\min(d(t),1/3)\bigr).
\]
At $t=p/n$ we have $u=r/p$, so $b=p\,d(t)+O(1)$ uniformly. Thus
\eqref{eq:small} gives $v_p(\det A_n)\ge n c(p/n)-O(1)$.
For fixed $0<\eta<1$, the prime number theorem on $[\eta n,n]$ gives
\[
 \liminf_{n\to\infty}\frac1{n^2}
 \sum_{\sqrt{3n}<p<n}v_p(\det A_n)\log p\ge\int_\eta^1 c(t)\dd t .
\]
Indeed, the restricted interval lies above $\sqrt{3n}$ for all
sufficiently large $n$, and $c$ is continuous on the corresponding
scaled interval. The rounding errors contribute $O(n)$ before
division by $n^2$. By nonnegativity we may let $\eta\downarrow0$.

For $0<h\le1/2$, substitute $1/t=k+u$, where $k\ge1$ and $0\le u<1$.
We split each integral at $h$ and $1-h$ and integrate by parts to obtain
\begin{align}
 J(h)&=\int_0^1 t\min(d(t),h)\dd t
 =\sum_{k=1}^\infty\int_0^1
        \frac{\min(u,1-u,h)}{(k+u)^3}\dd u \notag\\
 &=\frac12\sum_{k=1}^\infty
 \left(\frac1k+\frac1{k+1}-\frac1{k+h}-\frac1{k+1-h}\right).
 \label{eq:J}
\end{align}
Write $H_m=\sum_{j=1}^m 1/j$. In the first $m$ terms, the two positive
fractions sum to $H_m+H_{m+1}-1$. The sum to be subtracted is
\[
 \begin{cases}
 4H_{2m+1}-2H_m-4,&h=1/2,\\
 3H_{3m+2}-H_m-9/2,&h=1/3 ,
 \end{cases}
\]
by collecting terms with odd denominators and with denominators
prime to $3$, respectively. Hence $J(1/2)=(3-4\log2)/2$ and
$J(1/3)=(7/2-3\log3)/2$. This proves \eqref{eq:gammaG}, since
\begin{equation}\label{eq:closed}
 \int_0^1 c(t)\dd t=\frac{J(1/2)+J(1/3)}2
 =\frac{13}{8}-\log2-\frac34\log3=0.1078936029\ldots .
\end{equation}
\end{proof}

\section{Unequal cutoffs and repeated division}\label{sec:unequal}
Nishibuchi~\cite{Nishibuchi} varies the proportion of odd indices in a
related determinant. Here we favour even indices to increase the
contribution at $2$. We gain further by treating the reflected blocks
together modulo $p^2$.

\subsection{The choice of indices}
Let $24\mid n$ and put
\[
 \alpha=13/12,\qquad \beta=11/12,\qquad
 X=\{a\le\alpha n:a\text{ positive even}\}
 \cup\{a\le\beta n:a\text{ positive odd}\}.
\]
The set has $13n/24$ even and $11n/24$ odd elements. Let $K_X,S_X$ denote the restrictions of
\eqref{eq:K} and its symmetric form to $X$. Set
\[
 M_x^*=\begin{cases}
 \max(\alpha n,\beta n+x,3x),&x\text{ even},\\
 \alpha n+x,&x\text{ odd},
 \end{cases}
 \quad D_X=\diag\big(2\lcm(1,\ldots,M_x^*)\big)_{x\in X},
\]
and $A_X=D_XK_XD_X$.

\begin{lemma}\label{lem:cut}
The matrix $A_X$ is integral and nonsingular, with
\[
 \log|\det A_X|\le(1957/576+o(1))n^2,\qquad
 v_2(\det A_X)\ge\alpha^2 n^2-O(n\log n).
\]
\end{lemma}
\begin{proof}
For indices of opposite parity, take $x$ even and $y$ odd. Then
$x+y\le\beta n+x\le M_x^*$ and $x+y\le\alpha n+y=M_y^*$.
For indices of the same parity, both $(x+y)/2$ and $|x-y|/2$ are at
most $\alpha n$, so the extra factor of two in the scaling suffices. For odd $x$, both $2x$ and $3x/2$ are
at most $\alpha n+x$. Thus the denominator argument of
Lemma~\ref{lem:size} applies. The definiteness assertions in
Lemma~\ref{lem:sign} pass to principal submatrices, so the same Schur
complement argument gives nonsingularity. The leading constant in
the upper bound is
\[
 \int_0^\alpha\max(\alpha,\beta+u,3u)\dd u
 +\int_0^\beta(\alpha+u)\dd u=\frac{1957}{576},
\]
where the first integrand changes slope at $\alpha-\beta$ and $\beta/2$.
In the argument of Section~\ref{sec:second} the even nodes are now
$1^2,\ldots,m^2$ with $m=\alpha n/2$. The bounds there hold with
$\ell=\lfloor\log_2(3\alpha n)\rfloor$, since all indices are at most
$\alpha n$ and there are $n-m$ odd indices. Equation~\eqref{eq:finite-v2}
therefore gives the leading term $4m^2=\alpha^2 n^2$.
\end{proof}

\subsection{The loss near twice the dimension}
Define $P(t)=(\alpha-\beta-|t-2|)_+/2$. For $p>\alpha n$ and
$t=p/n$, we claim
\begin{equation}\label{eq:unequalrank}
 v_p(\det A_X)\ge n\big(\FN(t)-P(t)\big)
      +n\mathbf{1}_{\W}(p)\big(\FW(t)-\FN(t)\big)-O(1).
\end{equation}
Retain $h_X=\#\{x\in X:x<p/2\}$ indices as in the proof of
Proposition~\ref{prop:rank}. The calculations for ordinary and pole
indices apply to any such subset, with only its pole indices used
in the Schur complement. There are at most $p/6$ ordinary even indices.
Before taking positive parts, the bounds are
$2h_X-n-s(p)$ for $\W$ and $2h_X-n-s(p)-p/3$ for $\N$. Now
\[
 2h_X/n=\min(\alpha,t/2)+\min(\beta,t/2)+O(1/n)
 =\min(2,t)-P(t)+O(1/n).
\]
On the support $[2\beta,2\alpha]$ of $P$, the difference $\FN-P$
is affine on either side of $2$. Its values at $2\beta$, $2$ and
$2\alpha$ are $5/72$, $1/12$ and $7/72$, respectively. Hence $\FN\ge P$,
which proves \eqref{eq:unequalrank}. The difference between the two
profiles is unchanged, and
\begin{equation}\label{eq:base}
 J_*:=\int_0^\infty(\FN(t)-P(t))\dd t
 =\frac2{35}-\frac{(\alpha-\beta)^2}{2}=\frac{109}{2520}.
\end{equation}

\subsection{Common null vectors in reflected blocks}
Suppose $\sqrt{3\alpha n}<p\le\alpha n$. For $\epsilon=0,1$,
let $r_\epsilon$ be the number of positive integers $a$ of parity
$\epsilon$ satisfying
\begin{equation}\label{eq:admit}
 a<\begin{cases}p/3,&\epsilon=0,\\p/2,&\epsilon=1,\end{cases}
 \qquad
 a<|L_{k+\epsilon}n-kp|\quad(k=0,1,2,\ldots),
 \quad L_0=\alpha,\quad L_1=\beta,
\end{equation}
where $L$ is extended with period two.

\begin{proposition}\label{prop:twice}
Under these assumptions,
\[
 v_p(\det A_X)\ge 2\max(r_0,r_1).
\]
\end{proposition}
\begin{proof}
Each diagonal entry of $D_X$ has valuation one, so we may work with
$p^2K_X$. For each $x$ prime to $p$, divide the corresponding row by
$2x$, leaving rows with $p\mid x$ unchanged. The resulting
$p$-integral matrix $U$ has determinant of the same valuation as
$\det A_X$. On indices prime to $p$ it agrees with $p^2 S_X$.
As before, group the indices by their squares modulo $p$. Entries
between distinct classes vanish upon reduction, including those
between the zero class and any nonzero class.

If $r_0=r_1=0$, the assertion follows from Lemma~\ref{lem:cut}.
Otherwise, fix a parity $\epsilon$ with $r_\epsilon>0$. For any
counted $a$, its entire class in $X$ is
\[
 x_i=|a+ip|,\quad i\in\mathcal I=\{0\}\cup
 \{\pm k:k\ge1,\ kp<L_{k+\epsilon}n\}.
\]
Indeed, by \eqref{eq:admit} both $kp\pm a$ lie on the same side of
their common cutoff. Thus $\mathcal I$ is the same for every selected
center $a$ of this parity. It need not be an interval.

Write $u_i=\rho_1(x_i)$, $w_i=\rho_2(x_i)$ using \eqref{eq:residue}.
For fixed parity these quantities are independent of $a$ and
invariant under $i\mapsto-i$. At the center the first sum is empty
since $2a<p$. In the second sum, $3a<p$ for even $a$, while for
odd $a$ parity excludes the only possible multiple $e=p$.
Thus $u_0=w_0=0$. For $i\ne0$, the thresholds at $2|i|$ and
$3|i|$ are excluded as in Lemma~\ref{lem:reflect}. The only other
possible crossings, $3|i|\pm1$, require $a>p/3$ and are then
excluded by parity. Put
$h_i=g_1(x_i)-u_i/p\in\Z_{(p)}$, where $\Z_{(p)}$ denotes the rationals
integral at $p$. We also have
\begin{equation}\label{eq:regular}
 h_i\equiv h_{-i}\pmod p.
\end{equation}
Indeed, for $i>0$ the difference of the regular sums involves only
denominators in the intervals $dip-da<e<dip+da$ for $d=2,3$, with
multiples of $p$ omitted. The conditions on the denominators exclude
the endpoints. The reflection $e\mapsto 2dip-e$ preserves these
conditions and pairs reciprocals of opposite sign modulo $p$.

Put $\sigma_i=1$ for $i\ge0$ and $-1$ otherwise. For each selected
center, multiply row and column $x_i$ of the full matrix by the unit
$\lambda_{a,i}=1+ip/(2a)$. Denote the result by $U'$.
Let $J$ denote reversal on $\mathcal I$, sending $i$ to $-i$.

Write $U'_a$ for the block at $a$ and $B_a=2aU'_a$. Define
\[
 H_{ij}=\frac{u_i-u_j}{j-i},\qquad G_{ij}=\frac{h_i-h_j}{j-i}
 \quad(i\ne j),\qquad H_{ii}=\sigma_i w_i,\quad G_{ii}=0.
\]
For this parity $H$ is common to all selected centers, but $G$
may depend on $a$. We claim that
\begin{equation}\label{eq:straight}
 B_a\equiv H+pG\pmod{p^2}.
\end{equation}
Indeed, $0<|j-i|\le2\alpha n/p<p$ for distinct offsets and
$x_j^2-x_i^2=p(j-i)(2a+(i+j)p)$. Thus
\[
 (B_a)_{ij}=(H_{ij}+pG_{ij})
       \frac{2a\lambda_{a,i}\lambda_{a,j}}{2a+(i+j)p}.
\]
The last factor is congruent to $1$ modulo $p^2$, since its
numerator and denominator differ by $ijp^2/(2a)$.
On the diagonal, $x_i=\sigma_i(a+ip)$ gives
\[
 (B_a)_{ii}=\frac{a\lambda_{a,i}^2}{x_i}\,p^2g_2(x_i)
        \equiv \sigma_i w_i\pmod{p^2},
\]
as $a\lambda_{a,i}^2=a+ip+i^2p^2/(4a)$ and
$p^2g_2(x_i)\equiv w_i\pmod{p^2}$. This proves \eqref{eq:straight}.
In particular,
\[
 JHJ=-H,\qquad JGJ\equiv-G\pmod p,\qquad
 JB_aJ\equiv-B_a\pmod{p^2},
\]
by the symmetries of $u_i,w_i$ and \eqref{eq:regular}.

\medskip
\noindent\emph{A common reduction.}
It suffices to find a single vector $z\in\Z^{\mathcal I}$, nonzero
modulo $p$, such that for every selected center $a$,
\begin{equation}\label{eq:vector}
 B_a z\equiv0\pmod p,\qquad z\tr B_a z\equiv0\pmod{p^2}.
\end{equation}
Place a copy of $z$ on each selected class and extend it by zero
elsewhere. Each copy is both a left and a right null vector
modulo $p$, since each $B_a$ is symmetric and entries between
distinct classes vanish modulo $p$. For distinct selected centers $a,b$ and
$y_j=|b+jp|$, we have
\[
 U'_{x_i y_j}\equiv p\frac{u_i-u_j}{b^2-a^2}\pmod{p^2}.
\]
Indeed, $0<a,b<p/2$ ensures that the denominator is a unit, and the
final row and column multipliers are congruent to $1$ modulo $p$.
The right-hand side is skew-symmetric in $i,j$, so pairing it with
$z$ on both sides gives zero. The self-pairings vanish modulo $p^2$
by \eqref{eq:vector}, since $2a$ is a unit.

The copies have disjoint supports, and each has a unit coordinate.
We may therefore take them as the first columns of an invertible
matrix $Q$ over $\Z_{(p)}$. Then
\[
 Q\tr U'Q=\begin{pmatrix}p^2 C&pD\\pE&G_0\end{pmatrix},
 \qquad C\text{ of order }r_\epsilon,
\]
with all four coefficient matrices integral at $p$. Factoring $p$
from each of the first $r_\epsilon$ rows and then from each of the
first $r_\epsilon$ columns gives a valuation of at least $2r_\epsilon$.
Once we establish \eqref{eq:vector}, the proposition follows by
choosing a family of maximal size.

The $+1$ eigenspace of $J$ has one more dimension than the $-1$
eigenspace, since $0$ is the only index fixed by reversal.
As $JHJ=-H$, the matrix $H$ maps the larger eigenspace into the
smaller one. Its kernel therefore contains a nonzero rational vector
fixed by reversal. Scale this
vector to a primitive integer vector $z$. Then $Jz=z$, $Hz=0$ and
$z$ is nonzero modulo $p$. For each selected center we have
$JGJ\equiv-G\pmod p$, so $z\tr Gz\equiv-z\tr Gz\pmod p$ and hence
$z\tr Gz\equiv0\pmod p$. Equation~\eqref{eq:straight} now gives both
congruences in \eqref{eq:vector}.
\end{proof}

\subsection{A fourth power on a subspace}\label{sec:four}
Assume $n/384\le p\le\alpha n$ and $n$ sufficiently large. Then
$p^2>3\alpha n$ and all shifts below are bounded absolutely. Put
$d=\min_{k\ge0}|L_{k+1}n-kp|$ and suppose $d>p/2$.
Let $O,E$ be the odd and even positive integers below $p/2$, respectively, and put
\[
 P=\{c\in E:c>p/3,\ p-c<d\},\qquad T=O\cup\{p-c:c\in P\}.
\]
In this subsection $P$ denotes a set, distinct from the function $P(t)$.
Every $a\in T$ is odd and $a<\min(d,2p/3)$. The squares of these
centers are distinct modulo $p$ since no two sum to $p$.
As before, the full class consists of $|a+ip|$ for
$i\in\mathcal I=\{i\in\Z:|i|p<L_{i+1}n\}$. We use signed nodes $x=a+ip$
and write $S=S_X$ with entries indexed by their absolute values.

\begin{proposition}\label{prop:four}
Under these hypotheses,
\[
 v_p(\det A_X)\ge 2|O|+2\max(0,|O|-|E|+|P|-1)
 \ge p/2+\min(p/6,d-p/2)-O(1).
\]
\end{proposition}

Each of the $|O|$ first divisions contributes two powers of $p$.
For the second division we combine the resulting vectors. Adding the
centers $p-c$ for $c\in P$ leaves $|E|-|P|$ conditions from missing
nonzero square classes and one from the zero class. The conditions
need not be independent.

Let $\Lambda=\Z_{(p)}^X$ and use the bilinear form with matrix $U$
from Proposition~\ref{prop:twice}. We use the following elementary criterion twice.

\begin{lemma}[Lattice enlargement]\label{lem:enlarge}
Let an integral bilinear form on a free $\Z_{(p)}$-lattice $M$ have
nonzero determinant. Suppose $v_1,\ldots,v_r$ are independent modulo
$pM$, pair with $M$ on both sides in $p\Z_{(p)}$, and pair with
one another in $p^2\Z_{(p)}$. On $M+\sum_j\Z_{(p)}v_j/p$ the form
is integral and its determinant valuation decreases by $2r$.
\end{lemma}
\begin{proof}
Complete the reductions to a basis modulo $p$ and lift the additional
vectors. The resulting change of basis has unit determinant. Dividing
the first $r$ vectors by $p$ divides the corresponding rows and columns
by $p$. The pairing assumptions give integrality, including at their
intersections.
\end{proof}

Write $\op(p^k)$ for elements of $p^k\Z_{(p)}$, entrywise for matrices.
We use \eqref{eq:g} also for $j=3$.

\smallskip\noindent\emph{Interpolation of the boundary sums.} We separate the dependence on the center from the dependence on the shift.
Set $C=\{c\in E:c>p/3\}$ and
\[
 G(z)=\sum_{c\in C}\left(\frac1{c-p/2-z}+\frac1{c-p/2+z}\right)
 +\frac p6\sum_{\substack{c\in2\Z\\ |c|<p/3}}\frac1{(c-z)^2}.
\]
For odd $0<a<2p/3$, write $D_j(a)=g_j(a)-(-1)^{j-1}G^{(j-1)}(a)/(j-1)!$ for $j=1,2,3$. 
\begin{lemma}[Boundary interpolation]\label{lem:interpolation}
There are $C_0,D\in\Z_{(p)}$, independent of the odd center $0<a<2p/3$, with
\begin{equation}
 D_1(a)=C_0+\op(p^2),\quad D_2(a)=\op(p^2),\quad D_3(a)=D+\op(p^2).\label{eq:interp}
\end{equation}
\end{lemma}
\begin{proof}
The congruences include centers beyond $p/2$. The simple poles
in $G$ account for the crossing of $e=p$ in the first sum of
\eqref{eq:g}. The double poles correct the lower endpoint of the
telescoping sum below.

To prove \eqref{eq:interp}, write $\Delta G(z)=G(z+2)-G(z)$ and
\[
 R(z)=\frac1{z+1/2}+\frac1{z+3/2}-\frac1{z+1/3}-\frac1{z+5/3}.
\]
Then $\Delta g_j(a)=(-1)^{j-1}R^{(j-1)}(a)/(j-1)!$ by canceling boundary sums. In the second sum the new denominators are $3a+1,3a+5$. For $l=\min C$, $h=\max C$, the two terms at the upper end after telescoping $G$ are exactly the first two terms of $R$, since $h-p/2=-1/2$ or $-3/2$. At the lower end put $Q(u,z)=1/(u-2-z)-1/(u+z)$. The remaining terms are
\[
 Q(l-p/2,z)+(p/6)Q_u(l,z)
 \equiv Q(l-p/3,z)\pmod{p^2}.
\]
This gives the last two terms of $R$ since $l-p/3$ equals $1/3$ or $5/3$. The denominators of $Q(l,z)$ are units at odd $-1\le z<2p/3-2$. Thus the congruence survives two derivatives. At the upper end cancellation was exact, including any pole crossing. The initial constants for $j=1,3$ come from $a=1$. For $j=2$ use evenness of $G$ and $R'(-1)=-2g_2(1)$ to get $G'(1)\equiv-g_2(1)\pmod{p^2}$.

\end{proof}

For $i\in\mathcal I$, $i\ne0$, let $B_{ji}$ be the sums defining $g_j$ at $|i|p$ with the parity condition $e\equiv |i|p\pmod 2$ in the second sum. Put $B_{j0}=0$ and set
\[
 u_i=p(B_{1i}+i^2p^2D),\qquad
 w_i=p^2(\operatorname{sgn}(i)B_{2i}-2ipD).
\]
These are integral locally since $3|i|p<p^2$ for large $n$.
Here $u$ is even and $w$ is odd. At $x=a+ip$ we claim
\begin{align}
 g_1(|x|)&=G(x)+D_1(a)+u_i/p+\op(p^3),\notag\\
 \operatorname{sgn}(x)g_2(|x|)&=-G'(x)+w_i/p^2+\op(p^2).\label{eq:windows}
\end{align}
Indeed, for $m=2,3$ the change from the cutoff $m|i|p$
to $m|x|$ adds the terms at $m|i|p+e$ for $i>0$ and subtracts those
at $m|i|p-e$ for $i<0$, with $e$ as in \eqref{eq:g} at $a$. The
boundary $m|i|p$ is excluded by divisibility. Thus, with the sign
$\operatorname{sgn}(x)^{j-1}$ applied, the change uses
$(e/m+ip)^{-j}$ in place of $(m/e)^j$. For $i=0$ this is immediate. The only possible nonunit $e$ is $p$ for $m=2$ when $a>p/2$. Its translated term is exactly the pole $1/(x+c-p/2)$ of $G$, $c=p-a$, or its signed derivative. Remove this term before Taylor expansion. By Lemma~\ref{lem:interpolation} the remaining differences expand as $D_1(a)-ipD_2(a)+i^2p^2D_3(a)$ and $D_2(a)-2ipD_3(a)$ to the stated precisions. This proves \eqref{eq:windows}.

\smallskip\noindent\emph{A common vector and a second division.}
On the classes in $T$, \eqref{eq:windows} gives $S=S_G+S_U+\op(p^2)$. Here $S_G$ uses values $G(x)$ and diagonal $-G'(x)/(2x)$, and $S_U$ uses values $u_i/p$ and diagonal $w_i/(2xp^2)$. Indeed $D_1(a)$ cancels within a class and varies by $\op(p^2)$ between classes. Set
\[
 H_{ij}=(u_i-u_j)/(j-i)\quad(i\ne j),\qquad H_{ii}=w_i .
\]
Reversal anticommutes with $H$. Choose a symmetric vector $z$ in its rational kernel, scaled to be integral locally with a unit component. This exists because the symmetric subspace has one more dimension than the antisymmetric one. Write $Z_a$ for $z$ supported on class $a$. If $m=\sum z_i$, $q=\sum u_i z_i$, then
\begin{equation}
 H(iz_i)_i=(m u_i-q)_i.\label{eq:commute}
\end{equation}

Choose residues $r_a$ for $a\in O$ modulo $p$, subject to
\[
 F_0(c^2)=0\pmod p\quad(c\in(E\setminus P)\cup\{0\}),\qquad
 F_0(s)=\sum_{a\in O}\frac{r_a}{s-a^2}.
\]
The equations are linear and leave dimension at least $|O|-|E|+|P|-1$. Lift a basis to $\Z_{(p)}$ and use linear combinations of these lifts. Extend them to $a\in T\setminus O$ by $r_a=paF_0(a^2)$. Define
\[
 F(s)=\sum_{a\in T}\frac{r_a}{s-a^2},\qquad f(v)=2vF(v^2),\qquad
 h_a=\operatorname{reg}_{v=a}f(v),\qquad Y_{ai}=z_i(r_a+ip h_a).
\]
Here $\operatorname{reg}$ means the constant Laurent coefficient. In particular $r_a\equiv p h_a/2\pmod{p^2}$ on the added centers. Extend $Y$ by zero elsewhere.

The three estimates below control pairings with the original basis,
with the vectors already divided by $p$, and with one another. The
last estimate permits the second division.

\begin{lemma}[Cancellation on the selected classes]\label{lem:cancel}
For $V=S_G$ and for $V=S_U$ we have, on the rows in the classes of $T$,
\[
 VY=\op(1),\qquad Z_a\tr VY=\op(p)\quad(a\in O),\qquad
 Y\tr V\widetilde Y=\op(p^2)
\]
for any two allowed lifts $Y,\widetilde Y$.
\end{lemma}

The difficulty is the last estimate for $S_U$. Once the lower orders
cancel, the shifts enter the coefficient of $p$ through a single
moment. We evaluate the remaining factor on three shifts, for which
the moment is $2$, a unit. The quadratic form then reduces to a sum
of central differences. The linear terms cancel by summing the regular
part of a derivative over the residue field.

\begin{proof}
It suffices to check the last estimate for $\widetilde Y=Y$ by
polarization, since the lifts are closed under addition and $2$ is a unit.

\emph{Step 1. The poles of $G$.} Put $L(s)=\sum_{a,i}Y_{ai}/(s-(a+ip)^2)$. At every simple pole parameter $t=c-p/2$, $c\in C$, we have $L(t^2)=\op(p)$. For $c\notin P$ this follows from $L(t^2)\equiv m F_0(c^2)\equiv0\pmod p$. For $c\in P$ take $a=p-c$, so $t^2=(a-p/2)^2$. The other classes contribute $m h_a/(2a)$ modulo $p$. The local terms contribute
\[
 -\sum_i\frac{z_i(r_a/p+i h_a)}{2a(i+1/2)}
 \equiv -m h_a/(2a)\pmod p .
\]
The denominators $i+1/2$ are units for large $p$. For the simple pair $2t/(t^2-x^2)$ the matrix entry at $x,y$ is
\[
 -\frac{2t}{(t^2-x^2)(t^2-y^2)},
\]
including the diagonal by differentiation. Hence the pair contributes $-2t L(t^2)^2$ to $Y\tr S_G Y$. For $0<c<p/3$ even, the paired double poles give $-p/6$ times the derivative in $c$ of $-2cL(c^2)^2$, which lies in $\op(p^2)$ since $L(c^2)\equiv m F_0(c^2)\equiv0\pmod p$
and its derivative is integral. The zero pole gives $(p/6)L(0)^2$. Thus the energy is $\op(p^2)$. The same formulas give $S_GY=\op(1)$ on selected rows and $Z_a\tr S_GY=\op(p)$ for $a\in O$, since only added centers can have denominators of valuation one.

\smallskip\noindent\emph{Step 2. Cancellation of negative powers.}
For the residual matrix $S_U$, the diagonal class block has entries
\[
 \frac{H_{ij}}{p^2(2a+(i+j)p)}.
\]
Between classes $a\ne b$ the entries are $(u_i-u_j)/(p((b+jp)^2-(a+ip)^2))$.
Within class $a$, the coefficient of $p^{-2}$ in $S_UY$ vanishes by
$Hz=0$. Using $\sum_j H_{ij}jz_j=m u_i-q$ from \eqref{eq:commute},
the coefficient of $p^{-1}$ in row $ai$ is
\[
 \frac{m u_i-q}{2a}\left(h_a-\frac{r_a}{2a}\right).
\]
Class $b\ne a$ contributes $(m u_i-q)r_b/(b^2-a^2)$ at this order.
Summing cancels the displayed term since
$h_a-r_a/(2a)=\sum_{b\ne a}2a r_b/(a^2-b^2)$. Thus $S_UY=\op(1)$.
The constant terms cancel in $Z_a\tr S_UY$ by reversal of $(i,j)$.

\noindent\emph{Step 3. Reduction to three shifts.}
We show that the coefficient of $p$ in $Y\tr S_UY$ depends on the
shifts only through
\[
 \mathcal D = \sum_i i^2 z_i(m u_i-q).
\]
Hold $u,w,z,r,h$ fixed in the expansion. Within a class expand
\[
 \frac{(r_a+ip h_a)(r_a+jp h_a)}{2a+(i+j)p}
\]
through degree three and contract against $z_iH_{ij}z_j/p^2$.
The pure cubes vanish by $Hz=0$. For $i^2j$ the contraction without
$p^{-2}$ is $\sum_i i^2z_i\sum_j H_{ij}jz_j=\mathcal D$,
and symmetry gives the same for $ij^2$. Writing $s=i+j$, the cubic
coefficient before contraction is
$-r_a^2s^3/(2a)^4+r_a h_a s^3/(2a)^3-h_a^2ijs/(2a)^2$.
Between classes expand
\[
 \frac{(r_a+ip h_a)(r_b+jp h_b)}{(b+jp)^2-(a+ip)^2}
\]
through degree two and contract against $z_i z_j(u_i-u_j)/p$.
The weights are antisymmetric, so $ij$ contributes zero and $i^2,j^2$
give $\mathcal D,-\mathcal D$. Put $\Delta=b^2-a^2$.
The quadratic coefficients of $i^2,j^2$ in the reciprocal denominator
are $1/\Delta^2+4a^2/\Delta^3$ and $-1/\Delta^2+4b^2/\Delta^3$.
Their difference is $-2/\Delta^2$. The linear terms contribute
$2(a h_a r_b+b h_b r_a)/\Delta^2$ to the difference for the quotient.
Lower orders vanish by Step~2 and reversal. Thus the coefficient of $p$
is $\mathcal D$ times
\[
 2\sum_a\left(-\frac{3r_a^2}{(2a)^4}+\frac{3r_a h_a}{(2a)^3}
               -\frac{h_a^2}{(2a)^2}\right)
 +\sum_{a\ne b}\frac{2(a h_a r_b+b h_b r_a-r_a r_b)}{(b^2-a^2)^2},
\]
where the second sum is ordered. The discarded terms lie in $\op(p^2)$
since the remaining denominators are units.

To evaluate this shift-independent expression, use shifts $-1,0,1$
with $z=(1,1,1)$, $u=(1,0,1)$ and $w=(-1,0,1)$. Then $Hz=0$,
$m=3$, $q=2$ and $\mathcal D=2$. Keep $Y_{a0}=r_a$ and replace
$Y_{ai}$ for $i=\pm1$ by $ip f(a+ip)$. Since
$f(a+ip)=r_a/(ip)+h_a+\op(p)$, the change is $\op(p^2)$.
Its linear and quadratic contributions to the energy are both
$\op(p^2)$ by Step~2 and $S_U=\op(p^{-2})$.

Distinct outer coordinates do not couple, nor do central coordinates.
For $x=a+ip$, $i=\pm1$, the outer diagonal is $\lambda=i/(2xp^2)$ and
the coupling to the central vector is $\ell=-F(x^2)/p$. The new coordinate
$y=ip f(x)$ satisfies $\lambda y=-\ell$. Hence $\lambda y^2+2\ell y=-\lambda y^2=-i f(x)^2/(2x)$.
Summing gives the energy
\[
 -\sum_{a\in T}\bigl(J(a+p)-J(a-p)\bigr),\qquad J(v)=f(v)^2/(2v).
\]

\smallskip\noindent\emph{Step 4. Summation over the residue field.}
The odd rational function $J$ is proper with poles of order at most two at $\pm a$, $a\in T$, and is regular at zero. Write $b_a$ and $l_a$ for its Laurent coefficients of degrees $-1$ and $1$ at $a$. Then
\[
 J(a+p)-J(a-p)=2b_a/p+2p l_a+\op(p^3).
\]
The coefficients are locally integral since the points $\pm a$ are
distinct modulo $p$. Opposite residues agree and $J=O(v^{-3})$ at
infinity, so $\sum_a b_a=0$ over $\Q$. At each field element take the
constant Laurent coefficient of $J'$. A partial fraction $A/(v-c)^j$
of $J'$ has $j=2$ or $3$. It contributes zero at $c$ and a total of
$A\sum_{x\in\F_p^\times}x^{-j}=0$ elsewhere since $p>5$.
At $v=\pm c$ for $c\in E\setminus P$ we have
$f(v)\equiv2vF_0(c^2)\equiv0$, so $J'(v)\equiv0$.
Also $J'(0)=2F(0)^2\equiv0$. At $\pm a$ the constant coefficients
are both $l_a$ since $J'$ is even. Hence $2\sum_a l_a\equiv0\pmod p$.
The model energy is therefore $\op(p^2)$. Since its moment is the unit
$2$, the expression multiplying $\mathcal D$ vanishes modulo $p$,
even when the original moment is a nonunit.
\end{proof}

\begin{proof}[Proof of Proposition~\ref{prop:four}]
We now apply Lemma~\ref{lem:enlarge} twice.
Write $U=p^2 B S$ with $B_{xx}=1$ if $p\nmid x$ and $B_{xx}=2x$
otherwise, and $B$ diagonal. First put
\[
 \Lambda_1=\Lambda+\sum_{a\in O}\Z_{(p)} Z_a/p.
\]
The $Z_a$ are independent modulo $p$ by disjoint support. Within
each such class the leading matrix $H/(2a)$ of $p^2S$ kills $z$.
Between classes the entries of $U$ are divisible by $p$.
Also $Z_a\tr S Z_b$ is integral for $a,b\in O$. Indeed $S_G$ is
integral on these classes, and the order $p^{-1}$ terms of $S_U$
cancel by simultaneous reversal for $a=b$ and by antisymmetry of
$u_i-u_j$ for $a\ne b$. Thus $U$ is integral on $\Lambda_1$.

For the second step $Y/p\in\Lambda_1$ since
$Y\equiv\sum_{a\in O}r_a Z_a\pmod{p\Lambda}$.
In a basis containing the $Z_a/p$, the corresponding coordinates
of $Y/p$ reduce to $r_a$. The vectors from a basis of residue
solutions are therefore independent modulo $p\Lambda_1$.
Lemma~\ref{lem:cancel} and $S-S_G-S_U=\op(p^2)$ give $SY=\op(1)$ on selected rows. For every
other row $x$ let $c\in(E\setminus P)\cup\{0\}$ represent its
square, so $x^2\equiv c^2\pmod p$. Then
\[
 p(SY)_x\equiv
 \sum_{a\in O}\sum_i\frac{(p g_1(x)-u_i)z_i r_a}{a^2-c^2}
 =(q-mp g_1(x))F_0(c^2)\equiv0\pmod p.
\]
Indeed the denominators here are units, $p g_1(x)$ is integral,
and the added centers have coefficients divisible by $p$.
This includes $p\mid x$, explaining the condition at zero.

Since $BY=Y$ and $BZ_a=Z_a$, the pairings of $Y/p$ with
$\Lambda$ in both orders lie in $p\Z_{(p)}$. The same holds with
$Z_a/p$ by $Z_a\tr SY=\op(p)$. Finally,
$(Y/p)\tr U(\widetilde Y/p)=Y\tr S\widetilde Y=\op(p^2)$
by Lemma~\ref{lem:cancel}. We can therefore adjoin $Y/p^2$ for every basis
solution while preserving integrality.
Each division of a basis vector on both sides removes two
powers of $p$ from the determinant. This proves the first inequality.
For the second use $|O|\ge|E|$, $2|O|=p/2+O(1)$ and
$2|P|=\min(p/6,d-p/2)+O(1)$.
\end{proof}

\subsection{Summing the reflected contributions}
Let $D(v)=\min_{k\in\Z}|v-2k|$ and define
\[
 f(v)=\max\{\min(1/3,D(13v),D(11v+1)),
                \min(2/3,D(11v),D(13v+1))\}.
\]
For $t=p/n$ in $[1/384,\alpha]$, put $v=1/(12t)$. Then
$d/p=\min(D(11v),D(13v+1))$, and interchanging $11,13$ gives
the corresponding distance for even centers divided by $p$.
Counting integers of each parity in \eqref{eq:admit} gives
$v_p(\det A_X)\ge p f(v)-O(1)$ by Proposition~\ref{prop:twice}
when $d\le p/2$. When $d>p/2$, Proposition~\ref{prop:four} gives
the same bound, raising the odd cutoff from $1/2$ to $2/3$.
The accumulated $O(1)$ errors cost $O(n)$ after weighting by $\log p$.
The prime number theorem and the substitution above give
\begin{equation}\label{eq:cash}
 \liminf_{24\mid n,\ n\to\infty}\frac1{n^2}
 \sum_{n/384\le p\le\alpha n}v_p(\det A_X)\log p
 \ge\int_{1/13}^{32}\frac{f(v)}{144v^3}\dd v>0.182568 .
\end{equation}
For a reproducible integer check put $M=3432=24\cdot11\cdot13$
and $h_j=M f(j/M)$. Each $h_j$ is integral. The function is affine
on every mesh interval. Indeed its nonconstant pieces have integral
intercepts and slopes $\pm11,\pm13$. Their crossings have denominators
dividing $2,22,24$ or $26$, and intersections with the caps have
denominators dividing $33$ or $39$. All these divide $M$.
Integrating the linear interpolant on each interval and rounding down
after multiplication by $10^{18}$ gives
\[
 \sum_{j=264}^{32M-1}\left\lfloor
 \frac{10^{18} M((j+1)h_j+jh_{j+1})}{288j^2(j+1)^2}
 \right\rfloor=182568008771485052.
\]
To compute $MD(k/M)$ take the smaller of $r$ and $2M-r$, where
$r$ is the least nonnegative residue of $k$ modulo $2M$.

\section{From determinant estimates to densities}\label{sec:count}
\subsection{An inequality at each dimension}
Define the nonnegative function
\begin{equation}\label{eq:delta}
 F(t)=\FW(t)-\FN(t)
 =\pos{\min(11t/12-1,\ t/3,\ 1-t/12)}\qquad(t\ge0).
\end{equation}
Let
\begin{equation}\label{eq:R}
 I=\int_0^\infty F(t)\dd t=\frac{50}{11}-\frac2{35},\qquad
 R=\frac{1957}{576}-\frac{169}{144}\log 2-0.182568-\frac{109}{2520}.
\end{equation}

\begin{proposition}\label{prop:budget}
As $n\to\infty$ through the positive integers,
\begin{equation}\label{eq:budget}
 \sum_{p\in\W}F(p/n)\log p\le (R+o(1))n.
\end{equation}
\end{proposition}
\begin{proof}
Suppose first that $24\mid n$. By Lemma~\ref{lem:cut}, the sum of
$v_p(\det A_X)\log p$ over all primes is at most $(1957/576+o(1))n^2$.
The prime $2$ and the primes in \eqref{eq:cash} contribute at least
$((169/144)\log2+0.182568-o(1))n^2$. Since $\alpha<12/11$, these
primes lie outside the supports of both profiles. For
$12n/11<p<12n$ we apply \eqref{eq:unequalrank}. By \eqref{eq:base}
and the prime number theorem, the term common to both types of primes
contributes at least $(109/2520-o(1))n^2$, with a total rounding error
of $O(n)$. Subtracting these contributions and dividing by $n$ gives
the result.

For general $n$, pass to $24\lceil n/24\rceil$. On either support the
argument of $F$ changes by $O(1/n)$, so Lipschitz continuity and the
prime number theorem give a total change of $O(1)$.
\end{proof}

For the numerical bounds use $\log 2=2\sum_{j\ge0}3^{-(2j+1)}/(2j+1)$.
The error after $m$ terms is at most $9/8$ times the first omitted
term. Taking $m=20$ suffices for the decimals in
Theorems~\ref{thm:optimal}
and~\ref{thm:optlog}.

\begin{remark}[The one-third threshold without the second division]\label{rem:threshold}
Using only Proposition~\ref{prop:twice} replaces $2/3$ by $1/2$
in the odd part of $f$. The same mesh works since $22,26\mid M$.
The integer sum in Section~\ref{sec:unequal} becomes
$175192753675512506$, so we may retain $0.175192$ in \eqref{eq:cash}.
Replacing $0.182568$ by this value in \eqref{eq:R} gives
$R_0<2.366$. The lower-bound argument of Section~\ref{sec:optimal}
uses $R_0$ in place of $R$ in the definitions of $s_*$ and $b$. Then $9<s_*<10$, $bs_*>12/5$ and
$bs_*/6<12/11<s_*/6<12/7$. It gives a lower natural density
at least $12/(R_0+60/11)-6/5>0.3344>1/3$.
\end{remark}

\subsection{Logarithmic averaging}\label{sec:average}
We first derive the weighted bound from \eqref{eq:budget} alone.
Multiply \eqref{eq:budget} by $n^{-2}$ and sum over $1\le n\le N$.
The right-hand side is $(R+o(1))\log N$. On the left we retain only
primes $p\le N$. For each such $p$, the summand vanishes unless $n$
lies in $[p/12,11p/12]$.
The function $v\mapsto F(1/v)/v^2$ is piecewise smooth and compactly
supported in $(0,\infty)$. Its Riemann sum with mesh $1/p$ gives
\[
 \sum_{n\le N}\frac{F(p/n)}{n^2}
  =\frac1p\int_0^\infty\frac{F(1/v)}{v^2}\dd v+O(p^{-2})
  =\frac Ip+O(p^{-2}).
\]
The total error is bounded since $\sum_p(\log p)/p^2$ converges.
It follows that the upper weighted density of $\W$ is at most $R/I$.
The complementary lower weighted density is therefore at least
$1-R/I>0.4745769$. Section~\ref{sec:joint} improves this bound
by changing the cutoffs.

\subsection{Combining finitely many scales}
To allow for an uneven distribution of Wieferich primes up to $x$,
we rescale by $x$ and use several dilates of $F$.

\begin{lemma}\label{lem:dual}
For any fixed finite family of positive numbers $\mu_j$ and nonnegative
weights $y_j$, set $H(u)=\sum_j y_j F(u/\mu_j)$. Then
\begin{equation}\label{eq:dual}
 \liminf_{x\to\infty}\frac{\#\{p\le x:p\in\N\}}{\pi(x)}
 \ge \int_0^1\min(1,H(u))\dd u-R\sum_j y_j\mu_j .
\end{equation}
\end{lemma}
\begin{proof}
For each $j$, take $n_j=\lfloor\mu_j x\rfloor$ in \eqref{eq:budget}.
Uniformly for $p\le x$,
$F(p/n_j)=F((p/x)/\mu_j)+O_{\mu_j}(1/x)$ by Lipschitz continuity.
Omitting primes above $x$ and summing with weights $y_j$ gives
\[
 \frac1x\sum_{\substack{p\le x\\p\in\W}}H(p/x)\log p
 \le R\sum_jy_j\mu_j+o(1).
\]
Since $1\le H+(1-H)_+$, we bound the remainder by summing
$(1-H(p/x))_+\log p$ over all primes $p\le x$. After division by $x$,
this sum tends to $\int_0^1(1-H(u))_+\dd u$ by the prime number theorem.

For any set of primes, its share of $\sum_{p\le x}\log p$ differs
from its share of $\pi(x)$ by $o(1)$. Indeed, primes below
$x/(\log x)^2$ contribute $o(1)$ to both proportions, and above
this cutoff $\log p/\log x\to1$ uniformly. Taking complements gives
\eqref{eq:dual}.
\end{proof}

\subsection{Optimal scales for the natural density}\label{sec:optimal}
We consider the consequences of \eqref{eq:budget} alone.
Call a set $\mathcal A$ of odd primes admissible if
\begin{equation}\label{eq:admissible}
 \sum_{p\in\mathcal A} F(p/n)\log p\le (R+o(1))n
 \qquad(n\to\infty).
\end{equation}
Write $\mathcal A^c$ for its complement among the odd primes.
Proposition~\ref{prop:budget} shows that $\W$ is admissible.
The proof of Lemma~\ref{lem:dual} applies to every admissible set,
with $\mathcal A^c$ in place of $\N$.

\begin{theorem}\label{thm:optimal}
The supremum of the right-hand side of \eqref{eq:dual} over all
finite families of scales and weights is
\[
 D_*=\frac{12}{R+60/11}-\frac65=0.33593950649507\ldots .
\]
Every admissible set satisfies
\[
 \liminf_{x\to\infty}\frac{\#\{p\le x:p\in\mathcal A^c\}}{\pi(x)}
 \ge D_* ,
\]
and equality holds for some admissible set.
\end{theorem}

\begin{proof}
Put
\[
 c=\frac56,\qquad y=\frac{12}{R+60/11},\qquad
 b=c(y-1),\qquad s_*=\frac{12}{c+b}.
\]
Then $1/y=5s_*/72$ and $D_*=(6b-1)/5$.
By \eqref{eq:R}, $0.446<b<0.447$ and $9.37<s_*<9.40$.

\medskip
\noindent\emph{An upper bound for all scales.}
Consider
\[
 E=\bigcup_{k\in\Z}[b6^k,6^k],\qquad
 G(s)=\int_{sE}F(t)\dd t\quad(s>0).
\]
We claim that
\begin{equation}\label{eq:maximum}
 G(s)\le R\quad(s>0),\qquad G(s)=R\ \Longleftrightarrow\ s\in\{6^j s_*:j\in\Z\}.
\end{equation}
Since $6E=E$, it suffices to consider $2/b\le s\le12/b$.
Here $6bs\ge12$ and $s/36<12/11$. Only two intervals can meet the
interior of the support of $F$, so
\[
 G(s)=\int_{bs}^s F(t)\dd t+\int_{bs/6}^{s/6}F(t)\dd t .
\]
For $s\le12$ we use $F(t)\le1-t/12$ on the first interval
and $F(t)\le(11t/12-1)_+$ on the second. Thus
\[
 G(s)\le Q(s):=(1-b)s-\frac{1-b^2}{24}s^2+
 \frac{11}{24}\left(\frac{s}{6}-\frac{12}{11}\right)_+^2 .
\]
On $[2/b,72/11]$ we have $Q'(s)=(1-b)(1-(1+b)s/12)>0$.
On $[72/11,12]$ we have
\[
 Q(s)=\frac6{11}+(c-b)s-\frac{c^2-b^2}{24}s^2 .
\]
Its unique maximum is $Q(s_*)=6/11+6(c-b)/(c+b)=R$.
Both integral estimates are equalities at $s_*$ since
$bs_*>12/5$ and $bs_*/6<12/11<s_*/6<12/7$.

For $12\le s\le12/b$, the first integral is $(12-bs)^2/24$.
The function $G$ is continuously differentiable and, away from the
finitely many breakpoints in this interval,
\[
 G''(s)=\frac{b^2}{12}+\frac{F'(s/6)-b^2 F'(bs/6)}{36}
 \ge \frac{25b^2-1}{432}>0 ,
\]
since $-1/12\le F'\le11/12$ wherever $F'$ exists.
Hence $G$ is convex there. Both $G(12)$ and $G(12/b)=G(2/b)$
are strictly below $R$. Thus $s_*$ is the unique maximizer on
$[2/b,12/b]$, which proves \eqref{eq:maximum} by periodicity.

Let $U=E\cap[0,1]$ and $V=[0,1]\setminus U$. For every $\mu>0$,
\begin{equation}\label{eq:testset}
 \int_U F(u/\mu)\dd u\le\mu G(1/\mu)\le R\mu .
\end{equation}
For any family in Lemma~\ref{lem:dual}, bound $\min(1,H)$ by $H$ on
$U$ and by one on $V$. By \eqref{eq:testset} and $y_j\ge0$, the
right-hand side of \eqref{eq:dual} is at most
$|V|=1-6(1-b)/5=D_*$, where $|V|$ denotes length.

\medskip
\noindent\emph{Scales approaching the bound.}
Take $\mu_j=6^{-j}/s_*$ and $y_j=y$ for $j\ge0$.
Equality holds in \eqref{eq:testset} for each $\mu_j$ since
$G(6^j s_*)=R$ and the first interval of $E$ above one starts at
$6b>12/s_*$. These are the only scales giving equality throughout
\eqref{eq:testset}. Indeed, by \eqref{eq:maximum} the remaining
candidates are $\mu=6^k/s_*$ with $k\ge1$. The omitted interval
$[b6^k,6^k]\subset E$ lies above one and contributes
$\mu\int_{bs_*}^{s_*}F(t)\dd t>0$ to $\mu G(1/\mu)$.

Write $H_\infty(u)=y\sum_{j\ge0} F(u/\mu_j)$.

For $6^{-k-1}\le u\le6^{-k}$, $k\ge0$, put $t=s_*6^ku$.
Then $s_*/6\le t\le s_*$. Only $j=k-1,k,k+1$ can contribute,
with $k-1$ omitted if $k=0$, since $t/36<12/11$ and $36t>12$.
On $[s_*/6,2]$ we have
\[
 H_\infty(u)/y=F(t)+F(6t)=
 \begin{cases}
 5t/12,&s_*/6\le t\le12/7,\\
 1-t/6,&12/7\le t\le2 .
 \end{cases}
\]
The endpoint values are $1/y$ and $2/3>1/y$.
On $[2,72/11]$ only $F(t)$ remains. It increases up to $12/5$
and then decreases, crossing $1/y$ at $t=bs_*$ since $1-bs_*/12=1/y$. Finally, on $[72/11,s_*]$,
\[
 H_\infty(u)/y\le F(t)+F(t/6)=5t/72\le1/y .
\]
On $[6^{-k-1},6^{-k}]$ we have $u\in U$ precisely when $t\ge bs_*$
or $t=s_*/6$. Thus $H_\infty\le1$ on $U$ and $H_\infty\ge1$ on
$V\setminus\{0\}$.

Let $H_m$ and $B_m$ denote the sum and the right-hand side of
\eqref{eq:dual} for $0\le j<m$. On $U$ the integral of $H_m$
cancels the entire term $R\sum_{j<m}y_j\mu_j$. The omitted terms
vanish for $u>12\mu_m$. Hence
\[
 0\le D_*-B_m=\int_V(1-H_m(u))_+\dd u
 \le\frac{12}{s_*6^m}.
\]
Applying the lemma for each fixed $m$ and then letting $m\to\infty$
proves the lower bound. No finite family attains the supremum, since
its sum vanishes near zero and $V$ has positive length there.

\medskip
\noindent\emph{Sharpness among sets of primes.}
Take $\mathcal A=\{p:p\text{ is an odd prime in }E\}$.
The intersection of $E/n$ with $(12/11,12)$ consists of at most
two intervals by the reduction used in \eqref{eq:maximum}. The prime number theorem gives
$\sup_{0\le t\le12}|\vartheta(nt)/n-t|=o(1)$, where
$\vartheta(x)=\sum_{p\le x}\log p$. Partial summation on each
interval therefore gives, uniformly in the endpoints,
\[
 \frac1n\sum_{p\in\mathcal A} F(p/n)\log p
 =G(1/n)+o(1)\le R+o(1).
\]
Thus $\mathcal A$ is admissible. Along $x=6^m$, we have $E/x=E$.
The prime number theorem gives $\#\{p\le x:p\in\mathcal A\}/\pi(x)
\to |U|$ along this sequence. Indeed, one may first restrict to
$[6^{-J},1]$ after scaling by $x$ and then let $J\to\infty$, since
the omitted proportion is at most $6^{-J}+o(1)$ for fixed $J$.
The complementary lower density is therefore exactly $D_*$.
\end{proof}

In particular, taking $\mathcal A=\W$ gives the lower bound $D_*$
for $\N$. Section~\ref{sec:joint} improves this bound.

\subsection{Sharpness for the logarithmic weight}
For the weight $(\log p)/p$ we use a different admissible set.

\begin{theorem}\label{thm:optlog}
For every admissible set $\mathcal A$,
\[
 \limsup_{x\to\infty}\frac1{\log x}
 \sum_{\substack{p\le x\\p\in\mathcal A}}\frac{\log p}{p}
 \le \frac RI=0.52542301141680\ldots .
\]
Equality holds for some admissible set for which the limit exists.
Consequently $1-R/I=0.47457698858319\ldots$ is the largest lower
bound for the lower weighted density of $\mathcal A^c$ implied by
\eqref{eq:admissible}.
\end{theorem}
\begin{proof}
The upper bound follows from Section~\ref{sec:average}
with $\mathcal A$ in place of $\W$. Put $q=R/I\in(0,1)$ and
list the odd primes as $p_1<p_2<\cdots$. Include $p_k$ in $\mathcal A$
if $\lfloor kq\rfloor-\lfloor(k-1)q\rfloor=1$. Among the first $m$
odd primes exactly $\lfloor mq\rfloor$ are selected. The prime number
theorem and partial summation give
\[
 \vartheta_{\mathcal A}(x):=\sum_{\substack{p\le x\\p\in\mathcal A}}\log p
 =qx+o(x).
\]
Since $F$ is continuous and piecewise linear with compact support,
\[
 \frac1n\sum_{p\in\mathcal A} F(p/n)\log p
 =q\int_0^\infty F(t)\dd t+o(1)=R+o(1).
\]
This proves admissibility. A further partial summation gives
\[
 \sum_{\substack{p\le x\\p\in\mathcal A}}\frac{\log p}{p}
 =\frac{\vartheta_{\mathcal A}(x)}{x}
   +\int_2^x\frac{\vartheta_{\mathcal A}(t)}{t^2}\dd t
 =q\log x+o(\log x),
\]
as required.
\end{proof}

\section{Combining nine choices of the cutoffs}\label{sec:joint}
The example giving equality in Theorem~\ref{thm:optimal} satisfies a
single inequality. To improve the bound we change the relative
numbers of even and odd indices as well as the dimension. With a
shorter odd range, some low even indices have no partner modulo $p$.
After eliminating the other complete pairs, we can extract additional
factors from these indices.

\subsection{The common contribution below the larger cutoff}
In this section $d$ denotes the cutoff parameter, distinct from the
distance in Proposition~\ref{prop:four}. Take $d=d_0=808/9951$ or a rational
$0.43\le d\le0.45$. Put
$\alpha=1+d$, $\beta=1-d$, $A=\alpha n$ and $B=\beta n$, taking
$n$ a multiple of twice the denominator of $d$. Use $X,D_X,A_X$
from Section~\ref{sec:unequal} with these new cutoffs.
The proof of Lemma~\ref{lem:cut} uses only $A\ge B$ for integrality
and nonsingularity. The divided differences use $m=A/2$ and
$4m-2\le3A$, giving $v_2(\det A_X)\ge\alpha^2n^2-O(n\log n)$.
In the height integral the first integrand changes slope at
$2d,\beta/2$ for $d_0$ and at $\alpha/3$ alone for the other choices,
since then $\beta\le2\alpha/3$. Thus
\[
 \log|\det A_X|\le (H_d+o(1))n^2,\qquad
 H_d=\begin{cases}
 (13+6d+13d^2)/4,&d=d_0,\\
 2+7\alpha^2/6,&d\ne d_0.
 \end{cases}
\]

Write $t=p/n$, $D_j(u,t)=\min_{k\equiv j\ (2)}|u-kt|$ for $k\in\Z$,
and set
\[
 C_d(t)=\max\left\{
 \min(t/3,D_0(\alpha,t),D_1(\beta,t)),
 \min(2t/3,D_1(\alpha,t),D_0(\beta,t))\right\}.
\]
Fix $0<\eta<\alpha$. Uniformly for $\eta\le t\le\alpha$ we have
\begin{equation}\label{eq:jointreflection}
 v_p(\det A_X)\ge n C_d(t)-O_\eta(1).
\end{equation}
To see why the lower endpoint $1/384$ in Section~\ref{sec:four} may
be changed, put $L_0=\alpha$, $L_1=\beta$ in \eqref{eq:admit}.
The two distances for parity $j$ are $nD_j(\alpha,t)$ and
$nD_{1-j}(\beta,t)$. For any center below both distances, the
inequalities $|a\pm kp|\le L_{j+k}n$ for $k>0$ are both equivalent
to $kp<L_{j+k}n$. Thus each selected class has the same symmetric
shift set for its parity. All shifts have absolute value below
$\alpha/\eta$, while $p^2>3A$ for sufficiently large $n$.
Consequently distinct shifts remain distinct modulo $p$ and all
$i+1/2$ are units. Each summation index in the boundary sums is below
$p^2$. These are the size conditions in the block and boundary arguments.

For even centers Proposition~\ref{prop:twice} gives the first minimum
after counting both divisions. For odd centers write $\delta$ for the
smaller of the two distances. If $\delta\le p/2$, the same argument
applies. Otherwise every added center in Proposition~\ref{prop:four}
is below $\min(\delta,2p/3)$ and hence below $B$. The signed classes
therefore have the same shifts, and the missing squares depend only
on the centers. The interpolation and cancellation give
$p/2+\min(p/6,\delta-p/2)-O(1)$, yielding the second minimum.
Taking the larger bound proves \eqref{eq:jointreflection}.

\subsection{Unpaired even indices}
For the next two arguments assume $0.43\le d\le0.45$.
A pair consists of an odd $x<p/2$ and the even $y=p-x$, both in $X$.
In $S_X$ scale both rows and both columns of a pair by $p$.
The two sums $g_j(x)$ are integral at $p$ by parity. At $y$ the pole
of $g_1$ is $(2-3)/p$, since $2p$ is excluded from the second sum.
As $y^2-x^2=p(p-2x)$, the resulting pair block modulo $p$ has the form
\[
 \begin{pmatrix}0&u\\u&w\end{pmatrix},\qquad u\ne0.
\]
Its inverse has zero in the high--high position. Distinct such
pairs have distinct squares and their mutual blocks vanish modulo $p$.

\begin{lemma}\label{lem:unpaired}
Suppose $12n/11<p\le A$. Let $E$ and $P$ consist of the even
indices in $(0,p/3)$ and $(p/3,p/2)$ respectively. Retain $E,P$
and every pair with odd member $x\le B$, $x<p/2$. If $e=|E|$ and
$q$ indices are omitted, then
\[
 v_p(\det A_X)\ge 2e+(e-q)_+ .
\]
At least $(e-q)_+$ Smith factors are divisible by $p^3$.
\end{lemma}
\begin{proof}
Here $A<4p/3$, $B<2p/3$, and each low odd index has its partner.
All indices are units at $p$ and each entry of the scaling diagonal
has valuation one for large $n$. We may therefore use $U=p^2S_X$
over $\Z_{(p)}$. For $z\in E$, both $g_j(z)$ are integral at $p$.
No other node has its square modulo $p$, since $p\pm z$ are odd
and exceed $B$, while $2p-z>A$. Hence the $E$ rows and columns
of $U$ are divisible by $p$ and their mutual block by $p^2$.
Dividing each of these rows and columns by $p$ gives an integral
matrix $V$ and removes $2e$ powers of $p$.

In the retained part of $V$ the pairs have zero coupling to $P$
modulo $p$, and only their high members can couple to $E$.
By the inverse just computed, eliminating the pairs leaves the
$E,P$ block unchanged modulo $p$. This block is $S_{E\cup P}$
scaled on both sides by $p$ on $P$ alone. Its $P$ block reduces to
the diagonal with entries $-9/(2z)$, $z\in P$. Its Schur complement
on $E$ vanishes modulo $p$ by the proof of Proposition~\ref{prop:rank}.
Indeed $P=T_p$, so there are no missing poles, and the parity
correction is zero on even indices. The row factors $2z$ there
are units. Thus the retained nullity is $e$. Each restored row and
column increases rank by at most two and dimension by one, proving
the valuation bound.

For the Smith assertion eliminate $P$ and the pairs directly in $U$.
Their joint block is invertible over $\Z_{(p)}$. Scaling $E$ commutes
with taking this Schur complement, so the remaining matrix has form
\[
 \begin{pmatrix}p^3C&pD\\pD\tr&G\end{pmatrix},\qquad D\in\Z_{(p)}^{e\times q}.
\]
The kernel of $D\tr$ over $\Z_{(p)}$ is a direct summand of rank at
least $(e-q)_+$, since the image is free. Extending a basis of this
kernel gives that many columns divisible by $p^3$. In Smith coordinates
their reductions modulo $p$ remain independent and are supported on
the factors divisible by $p^3$.
\end{proof}

In this range $C_d(t)=t/3$, since $2p-A$ and $p-B$ exceed $p/3$
and $A-p<p/3$. We have $e=p/6+O(1)$ and
$q=n-p/4-\min(B,p/2)+O(1)$. After subtracting $2e$, the additional contribution divided by $n$
is bounded below, up to $O(1/n)$, by
\[
 G_d(t)=5t/12+\min(\beta,t/2)-1\qquad(12/11<t\le\alpha).
\]
It is nonnegative since $12/11<2\beta<\alpha$ and the first piece
starts at zero. Extend it by zero elsewhere.

\subsection{Above the larger cutoff}
Still with $0.43\le d\le0.45$, take $p>A$. There are
$h=(\min(A,p/2)+B)/2+O(1)$ indices below $p/2$.
Proposition~\ref{prop:rank} on this subset gives rank at most
$s(p)+2(n-h)$ for Wieferich primes and at most $s(p)+2(n-h)+B$
in general, since there are $B/2$ odd indices. Thus the valuation
divided by $n$ is at least
$W_d(t)=\pos{\min(\alpha,t/2)+\beta-1-t/12}$ for Wieferich primes
and $(W_d(t)-\beta)_+$ for all primes, up to $O(1/n)$.

For $\alpha<t<12/7$ we improve the common bound.
For each odd $p-A<x\le B$, retain the pair $(x,p-x)$.
Here $p-A<B<p/2$ and both scalings of each pair contain $p$,
since $A+x>p$ and $3(p-x)>p$. Temporarily omit the high singletons
and the $(p-A)/2+O(1)$ low unpaired odd indices.
On low even nodes $z$ the scaling contains $p$ precisely for $z\in T_p$,
since $B+p/2<p$. After removing unit scalings, the same pair elimination
as in Lemma~\ref{lem:unpaired} leaves the low even block unchanged
modulo $p$. Its rank is at most $s(p)$. If there are $r$ pairs,
the high singletons number $n-h-r$. Restoring the omitted indices
gives rank at most
\[
 s(p)+2r+2(n-h-r)+p-A+O(1).
\]
Thus the valuation is at least $2h-n-s(p)-(p-A)-O(1)$.
Since $2h=p/2+B+O(1)$ and $A+B=2n$, this is
$n-7p/12-O(1)$.
Consequently, for $t>\alpha$ the common profile $N_d$ and the
additional Wieferich profile $P_d=W_d-N_d$ are
\begin{align*}
 N_d(t)&=\begin{cases}1-7t/12,&\alpha<t<12/7,\\
 (W_d(t)-\beta)_+,&t\ge12/7,\end{cases}\\
 P_d(t)&=\pos{\min(t-\alpha,5t/12-d,\beta,1-t/12)} .
\end{align*}
Extend both by zero below or at $\alpha$. The knots of $P_d$ are
$\alpha,12/7,12/5,12d,12$. The positive parts of $N_d$ lie between
$\alpha$ and $12/7$ and between $12/5$ and $12d$, with a change
of slope at $2\alpha$ in the latter interval.

For $d=d_0$ the ratio of even to odd indices is $10759:9143$. Take $G_d=0$, $P_d=F$ and
$N_d(t)=\FN(t)-(2d-|t-2|)_+/2$. Indeed $\alpha<12/11$ and
\eqref{eq:unequalrank} applies with the new cutoffs. At $2\beta,2,2\alpha$
the values of $N_d$ are $7\beta/6-1,1/6-d,1-5\alpha/6$,
all positive. This verifies the required domination throughout
the interval of the triangular loss.

\subsection{A rational certificate}
For each cutoff parameter in Table~\ref{tab:joint} put
$\eta_d=\alpha/4096$ except that $\eta_{d_0}=2^{-19}$. Define
\[
 R_d=H_d-\alpha^2\log2-\int_{\eta_d}^{\alpha}C_d(t)\dd t
            -\int_0^{12}(G_d(t)+N_d(t))\dd t.
\]
By the prime number theorem, summing the valuation bounds as in
Proposition~\ref{prop:budget} gives
\begin{equation}\label{eq:jointbudget}
 \sum_{p\in\W} P_d(p/n)\log p\le (R_d+o(1))n .
\end{equation}
There is no overlap between $G_d$ and $N_d$. On the support
of $G_d$ the term $2e$ has already been counted in $C_d$.

The following integers give upper bounds $\widehat R_d$ for $R_d$
after division by $10^{11}$.
\begin{center}
\begin{tabular}{@{}rr@{\qquad}rr@{\qquad}rr@{}}
\toprule
$d$&$10^{11}\widehat R_d$&$d$&$10^{11}\widehat R_d$&$d$&$10^{11}\widehat R_d$\\
\midrule
$d_0$&235823683802&0.4361&220050114225&0.4367&219974712185\\
0.4355&220125413545&0.4363&220024992253&0.4372&219911793214\\
0.4357&220100324399&0.4364&220012426873&0.4444&218997822715\\
\bottomrule
\end{tabular}
\end{center}
Here are details for reproducing the rounding. Use the first 25 terms
of the series for $\log2$ in Section~\ref{sec:count} and integrate
$G_d,N_d$ by the midpoint rule on their affine pieces, with $\alpha$
as a separate endpoint. For $C_d$ sort the distinct points
\[
 y=j/r\in[1/\alpha,1/\eta_d],\quad j\in\Z,\quad
 r\in\{2\alpha,2\beta,3\alpha,3\beta,\alpha+\beta,\alpha-\beta\}.
\]
Indeed $yC_d(1/y)$ has constant pieces $1/3,2/3$ or lines of
slope $\pm\alpha,\pm\beta$ with integral intercepts. The grid
includes all possible crossings and turns of the distances.
Hence $C_d$ is affine between consecutive reciprocal points.
Include both endpoints. Put $b=24$ for $d_0$ and $b=20$ otherwise.
For consecutive $y<z$ add
\[
 10^{-b}\left\lfloor 10^b(1/y-1/z)
       \frac{C_d(1/y)+C_d(1/z)}2\right\rfloor .
\]
Use this lower sum in $R_d$ and round the result up to the next
multiple of $10^{-11}$. For $d_0$ the $5\,327\,486$ intervals give
the integer sum $180749538996144423796957$ before division by $10^{24}$.
Rounding each term down loses less than $5\,327\,486\cdot10^{-24}$
in the truncated integral.

\begin{table}[htbp]
\caption{The 32 triples used in the proof. All decimals are exact.}\label{tab:joint}
\centering\small
\begin{tabular}{@{}rrr@{\qquad}rrr@{}}
\toprule
$d_i$&$s_i$&$y_i$&$d_i$&$s_i$&$y_i$\\
\midrule
0.4444&9.361464&0.6403585&$d_0$&61017.628397&0.4397644\\
$d_0$&9.684393&1.0158988&0.4361&331628.304725&0.5123224\\
0.4361&52.962026&0.5396254&$d_0$&339822.415528&0.6879627\\
$d_0$&54.695998&0.7449771&$d_0$&350757.212985&0.4147916\\
$d_0$&56.576899&0.3435818&0.4367&1905812.116008&0.5401867\\
0.4372&305.259822&0.5562361&$d_0$&1952505.946780&0.6870570\\
$d_0$&314.910324&0.6790694&$d_0$&2015817.455132&0.3981919\\
$d_0$&324.925354&0.3975018&0.4364&10959443.745293&0.5563749\\
0.4372&1754.426875&0.5619001&$d_0$&11223528.312389&0.6810785\\
$d_0$&1812.951169&0.6813132&$d_0$&11591394.578021&0.3870150\\
$d_0$&1868.996775&0.3900677&0.4363&63043035.219155&0.5659228\\
0.4364&10087.227176&0.5895575&$d_0$&64561313.564635&0.6830334\\
$d_0$&10423.953038&0.6560815&$d_0$&66643915.411569&0.3935122\\
$d_0$&10745.582487&0.3902812&0.4355&362845561.736783&0.4923091\\
0.4357&57774.773320&0.4896452&$d_0$&371649996.826439&0.7293567\\
$d_0$&59216.103643&0.6851077&$d_0$&383427313.797601&0.4828396\\
\bottomrule
\end{tabular}
\end{table}

\begin{proof}[Proof of Theorem~\ref{thm:natural}]
For the triples in Table~\ref{tab:joint} put
$H(u)=\sum_i y_iP_{d_i}(s_i u)$. Apply \eqref{eq:jointbudget}
with $n$ rounded down from $x/s_i$ to the required multiple for
$d_i$. The change in each argument for $p\le x$ is $O(1/x)$,
and all nine functions are Lipschitz. The proof of
Lemma~\ref{lem:dual} therefore gives
\[
 \liminf_{x\to\infty}\frac{\#\{p\le x:p\in\N\}}{\pi(x)}
 \ge \int_0^1\min(1,H(u))\dd u-\sum_i y_i\widehat R_{d_i}/s_i .
\]
To check the integral, insert between $0$ and $1$ every interior
point $t/s_i$ for a knot $t$ of $P_{d_i}$. For $F$ the knots are
$12/11,12/7,12/5,12$. On each resulting interval $[a,b]$ insert
$a+(b-a)(1-H(a))/(H(b)-H(a))$ if the two endpoint values strictly
straddle $1$. Summing width times the mean of the clipped endpoint
values on the refined intervals gives, by rational arithmetic,
\[
 \int_0^1\min(1,H(u))\dd u>0.817311496915823,\qquad
 \sum_i y_i\widehat R_{d_i}/s_i<0.480543919966697.
\]
The difference exceeds $0.336767576949126$, as required.
\end{proof}

\begin{proof}[Proof of Theorem~\ref{thm:log}]
In logarithmic averaging each dilation scales the cost and the integral
by the same factor, so a nonnegative combination gives a weighted mean
of their ratios. We use $d_0$ alone. Here $P_{d_0}=F$ and
$\int N_{d_0}=2/35-2d_0^2$. Equation~\eqref{eq:jointbudget} applies
for $19902\mid n$. Rounding down to the preceding multiple changes
each weight by $O(1/n)$ for $p\le12n$, with total cost $O(1)$ by the
prime number theorem. Section~\ref{sec:average} now gives
\[
 1-\widehat R_{d_0}/I=1-2.35823683802/I>0.4745826489
\]
as a lower bound for the weighted density.
\end{proof}

\section{Numerical checks and scope}\label{sec:checks}
The programs \texttt{joint.py} and \texttt{logarithmic.py} verify the numerical
certificates for Theorems~\ref{thm:natural} and~\ref{thm:log} by exact arithmetic.
The program \texttt{log\_direct.py} independently checks the latter by
integrating in $t$. The tests on individual matrices are illustrative.
Theorems~\ref{thm:optimal} and~\ref{thm:optlog} concern
\eqref{eq:admissible} for the specified $R$. The supplement compares
the weighted expressions as the cutoffs vary. Neither proof requires
this comparison, and we make no claim of optimality for the joint bound.

\subsection*{Use of artificial intelligence}
The author used ChatGPT (OpenAI) and Claude (Anthropic) to assist with
mathematical arguments, computational scripts, and editing of the manuscript.
The author reviewed all content and takes full responsibility for the paper.

\end{document}